\documentclass[12pt,reqno]{amsart}
\usepackage[T1]{fontenc}
\usepackage[skip=5pt plus1pt, indent=20pt]{parskip}
\usepackage{palatino}
\usepackage{mathpazo}
\usepackage{amsmath,amssymb,mathrsfs}
\usepackage{microtype}
\usepackage{enumitem}
\usepackage{xcolor}
\colorlet{mdtRed}{red!50!black}
\colorlet{dblue}{blue!50!black}
\usepackage[colorlinks,pagebackref=true]{hyperref}
\hypersetup{linkcolor=dblue,citecolor=dblue,filecolor=mdtRed,urlcolor=mdtRed}
\renewcommand*{\backref}[1]{}
\renewcommand*{\backrefalt}[4]{[{%
		\ifcase #1 Not cited.%
		\or $\uparrow$~#2.%
		\else $\uparrow$~#2.%
		\fi%
	}]}

\setlist[enumerate,1]{label=\textup{(\roman*)},leftmargin=2.2em}

\newtheorem{theorem}{Theorem}[subsection]
\newtheorem{proposition}[theorem]{Proposition}
\newtheorem{lemma}[theorem]{Lemma}
\newtheorem{corollary}[theorem]{Corollary}

\theoremstyle{definition}
\newtheorem{definition}[theorem]{Definition}
\newtheorem{example}[theorem]{Example}

\newtheorem{problem}[theorem]{Problem}

\theoremstyle{remark}
\newtheorem{remark}[theorem]{Remark}

\numberwithin{equation}{subsection}

\renewcommand{\ker}{\mathrm{Ker}}

\newcommand{\doi}[1]{\href{https://doi.org/#1}{doi:#1}}
\newcommand{\arxiv}[1]{\href{https://arxiv.org/abs/#1}{arXiv:#1}}

\numberwithin{equation}{subsection}

\newcommand{\C}{\mathbb{C}}
\newcommand{\R}{\mathbb{R}}
\newcommand{\PP}{\mathbb{P}}
\newcommand{\Gm}{\mathbb{G}_m}
\newcommand{\Ga}{\mathbb{G}_a}
\newcommand{\g}{\mathfrak{g}}
\newcommand{\h}{\mathfrak{h}}
\newcommand{\kk}{\mathfrak{k}}
\newcommand{\q}{\mathfrak{q}}
\newcommand{\OO}{\mathcal{O}}
\newcommand{\K}{\mathcal{K}}
\newcommand{\A}{\mathcal{A}}
\newcommand{\LL}{\mathcal{L}}
\newcommand{\lra}{\longrightarrow}
\newcommand{\can}{\mathrm{can}}
\newcommand{\reg}{\mathrm{reg}}
\newcommand{\sst}{\mathrm{ss}}
\newcommand{\aff}{\mathrm{aff}}
\newcommand{\ant}{\mathrm{ant}}
\newcommand{\Id}{\mathrm{Id}}
\DeclareMathOperator{\ad}{ad}

\DeclareMathOperator{\At}{At}
\DeclareMathOperator{\Aut}{Aut}
\DeclareMathOperator{\Hom}{Hom}
\DeclareMathOperator{\End}{End}
\DeclareMathOperator{\GL}{GL}
\DeclareMathOperator{\SL}{SL}
\DeclareMathOperator{\Lie}{Lie}
\DeclareMathOperator{\Sym}{Sym}
\DeclareMathOperator{\Conn}{Conn}
\DeclareMathOperator{\Loc}{Loc}
\DeclareMathOperator{\NF}{NF}
\DeclareMathOperator{\codim}{codim}
\DeclareMathOperator{\pr}{pr}
\newcommand{\quot}{/\!\!/}

\setlist[enumerate,1]{label=\textup{(\roman*)},leftmargin=2.4em}

\begin{document}

\title[Adapted Connections and GIT Quotients]{Adapted Connections on Equivariant Bundles and Descent to GIT Quotients}

\author{Arjun Paul}

\address{Department of Mathematics and Statistics, Indian Institute of Science Education and Research Kolkata, Mohanpur 741246, Nadia, West Bengal, India.}

\email{arjun.paul@iiserkol.ac.in}

\date{\today}



\thanks{Corresponding author: Arjun Paul}

\begin{abstract}
Let $G$ be a connected linear algebraic group acting algebraically on a connected smooth complex projective variety $X$, and let $H$ be a complex Lie group. We show that every holomorphic principal $H$-bundle $E_H$ on $X$ admitting a holomorphic connection has a unique $G$-equivariant structure to which some, and hence every, holomorphic connection on $E_H$ is strongly adapted. Using this, we describe all $G$-equivariant structures on $E_H$, and determine which of them admit an adapted, or a strongly adapted, holomorphic connection. When $G$ is reductive, we show that the isotropy representations and the equivariant characteristic classes of an equivariant bundle admitting a holomorphic connection are given by a single homomorphism from $G$ to $H$. We also show that, for $G$ reductive, the category of vector bundles with holomorphic connection on $X$ is equivalent to the corresponding category on the GIT quotient $X/\!\!/G$, which may be singular, for any linearization with non-empty semistable locus. Finally, we prove an analogous result for the maximal rationally connected fibration of $X$, and use it to reduce a question of Atiyah on existence of flat holomorphic connections to the case of varieties that are not uniruled.
\end{abstract}

\maketitle

\setcounter{tocdepth}{1}
\tableofcontents

\section{Introduction}

\subsection{Background and motivation}
Let $G$ be a connected complex Lie group acting holomorphically on a connected complex manifold $X$, and let $\g$ be the Lie algebra of $G$. Let $H$ be a complex Lie group, and let $E_H$ be a holomorphic principal $H$-bundle on $X$. A {\it $G$-connection} on $E_H$ is a $\C$-linear map $h$ from $\g$ to the space of $H$-invariant holomorphic vector fields on $E_H$ such that for each $v \in \g$, the vector field $h(v)$ is a lift of the vector field $v'$ on $X$ given by $v$. This notion was introduced in \cite{BP17} to study when a principal bundle on $X$ admits a $G$-equivariant structure; see also \cite{KP24} for the case of complete $G$-varieties that may be singular. Any lift of the action of $G$ on $X$ to $E_H$ gives a $G$-connection on $E_H$.

The relation between $G$-connections and holomorphic connections on $E_H$ was studied in \cite{BPS17}. A holomorphic connection $\eta$ on $E_H$ is said to be {\it adapted} to a $G$-connection $h$ if the horizontal distribution of $\eta$ is preserved by the vector fields $h(v)$, for all $v \in \g$. It is said to be {\it strongly adapted} to $h$ if, moreover, all the vector fields $h(v)$ are horizontal with respect to $\eta$. If $h$ is given by a lift $\rho_E$ of the action of $G$ to $E_H$, then $\eta$ is adapted to $h$ if and only if $\eta$ is $G$-invariant.

In \cite[Theorem 4.3]{BPS17}, a holomorphic connection $\eta$ on $E_H$ is fixed, and a criterion is given for existence of a $G$-connection on $E_H$ to which $\eta$ is adapted. When one studies equivariant bundles, it is the equivariant structure that is given, and one looks for a connection compatible with it. Therefore, it is natural to ask the following.

\begin{problem}\label{prob:main}
Let $E_H$ be a $G$-equivariant holomorphic principal $H$-bundle on $X$. Suppose that $E_H$ admits a holomorphic connection.
\begin{enumerate}
\item When does $E_H$ admit a holomorphic connection that is adapted (respectively, strongly adapted) to the given $G$-equivariant structure?
\item Which bundles with holomorphic connections on $X$ descend to a quotient of $X$ by $G$, and which connections on the quotient arise in this way?
\end{enumerate}
\end{problem}

For the action of a finite group on a compact Riemann surface, existence of equivariant holomorphic connections on equivariant principal bundles is studied in \cite{Bis26}. The two parts of Problem \ref{prob:main} are related. Indeed, a connection on $X$ that is pulled back from a quotient is strongly adapted to the natural equivariant structure, whereas an adapted connection need not descend to the quotient (see Remark \ref{rem:taut}).

\subsection{Main results}
In this article, we answer Problem \ref{prob:main} when $X$ is compact and $G$ is a linear algebraic group. We assume that the action of $G$ on $X$ is {\it meromorphic} in the sense of Fujiki \cite{Fuj78}. This holds for algebraic actions on smooth projective varieties, and for the action of the linear algebraic part of $\Aut^0(X)$ on a compact K\"ahler manifold $X$ (see \S\ref{sec:mero}). We first show that there is exactly one equivariant structure for which strongly adapted connections exist, and that for this structure all holomorphic connections are strongly adapted.

\begin{theorem}[see Theorem \ref{thm:canonical}]\label{thm:A}
Let $G$ be a connected linear algebraic group acting meromorphically on a compact connected complex manifold $X$. Let $E_H$ be a holomorphic principal $H$-bundle on $X$ that admits a holomorphic connection. Then there is a unique lift $\rho_{\can}$ of the action of $G$ to $E_H$ such that some holomorphic connection on $E_H$ is strongly adapted to $\rho_{\can}$. Moreover, we have the following.
\begin{enumerate}
\item Every holomorphic connection on $E_H$ is strongly adapted to $\rho_{\can}$.
\item For each $x \in X$, the isotropy subgroup $G_x$ acts trivially on the fiber $(E_H)_x$ via $\rho_{\can}$.
\item The action $\rho_{\can}$ commutes with all holomorphic automorphisms of $E_H$ over $\Id_X$.
\end{enumerate}
\end{theorem}

In other words, a principal $H$-bundle with holomorphic connection on $X$ is the same as a principal $H$-bundle with holomorphic connection on the quotient stack $[X/G]$; see Corollary \ref{cor:stack}. We give an example to show that this fails if $G$ is not linear (see Example \ref{ex:nonlinear}).

Let $\Aut(E_H)$ be the group of holomorphic automorphisms of $E_H$ over $\Id_X$. It follows from Theorem \ref{thm:A} that any lift $\rho_E$ of the action of $G$ to $E_H$ is of the form
\begin{equation}\label{eq:introchi}
\rho_E(g) = \rho_{\can}(g)\circ\chi(g), \quad \forall\ g \in G,
\end{equation}
for a unique holomorphic group homomorphism $\chi : G \lra \Aut(E_H)$. Then we have the following answer to the first part of Problem \ref{prob:main}.

\begin{theorem}[see Theorem \ref{thm:adapted} and Example \ref{ex:unipotent}]\label{thm:B}
Let $X$, $G$ and $E_H$ be as in Theorem \ref{thm:A}. Let $\rho_E$ be a lift of the action of $G$ to $E_H$, and let $\chi$ be as in \eqref{eq:introchi}. Then we have the following.
\begin{enumerate}
\item $E_H$ admits a holomorphic connection strongly adapted to $\rho_E$ if and only if $\chi$ is trivial.
\item A holomorphic connection $\eta$ on $E_H$ is adapted to $\rho_E$ if and only if $\chi(G)$ preserves $\eta$. The obstruction for existence of such an $\eta$ is a cohomology class in $H^1(G, H^0(X, \Omega^1_X\otimes\ad(E_H)))$, where $G$ acts via $\chi$.
\item $E_H$ admits a holomorphic connection adapted to $\rho_E$ if and only if it admits a holomorphic connection adapted to the restriction of $\rho_E$ to the unipotent radical of $G$. In particular, such a connection always exists if $G$ is reductive.
\item If $G$ is not reductive, then $E_H$ need not admit a holomorphic connection adapted to $\rho_E$.
\end{enumerate}
\end{theorem}

For $G$ reductive, existence of an adapted connection in Theorem \ref{thm:B} (iii) follows by averaging over a maximal compact subgroup, and a version of it holds for algebraic groups that are not necessarily linear (see Proposition \ref{prop:nonlinear}). Existence of an adapted connection has the following consequence.

\begin{theorem}[see Theorems \ref{thm:isotropy} and \ref{thm:classes}]\label{thm:C}
Let $G$ be a connected reductive linear algebraic group acting meromorphically on a compact connected complex manifold $X$. Let $E_H$ be a $G$-equivariant holomorphic principal $H$-bundle on $X$ that admits a holomorphic connection. Then there is a holomorphic group homomorphism $\tau : G \lra H$ such that for each $x \in X$, the isotropy representation of $G_x$ on $(E_H)_x$ is given by $\tau\vert_{G_x}$, up to conjugation by elements of $H$. Moreover, $\tau$ is unique up to conjugation by elements of $H$. If $X$ is K\"ahler and $H$ is linear algebraic, then for each $P \in \Sym^k(\h^*)^H$, the equivariant characteristic class $c_P^G(E_H) \in H^{2k}_G(X, \C)$ is the image of $(B\tau)^*c_P \in H^{2k}(BG, \C)$.
\end{theorem}

Next, we consider the second part of Problem \ref{prob:main}. Let $X$ be a connected smooth complex projective variety with an algebraic action of a connected reductive linear algebraic group $G$. Fix a $G$-linearized ample line bundle on $X$ whose semistable locus $X^{\sst}$ is non-empty, and let $\pi : X^{\sst} \lra X\quot G$ be the associated GIT quotient. Let $\Conn(X)$ be the category of holomorphic vector bundles on $X$ equipped with holomorphic connections. The projective variety $Y := X\quot G$ is normal, but it may be singular. Let $\Conn(Y)$ be the category of vector bundles on $Y$ equipped with a holomorphic connection over the smooth locus of $Y$; see Definition \ref{def:connY}. Then we have the following.

\begin{theorem}[see Theorem \ref{thm:git}]\label{thm:D}
There is an equivalence of tensor categories
$$\Conn(X) \stackrel{\simeq}{\lra} \Conn(X\quot G), \quad (E, \nabla) \longmapsto \left((\pi_*(E\vert_{X^{\sst}}))^G, \nabla^{\pi}\right),$$
under which flat connections correspond to flat connections. In particular, the category $\Conn(X\quot G)$ is independent of the choice of the $G$-linearized ample line bundle with non-empty semistable locus.
\end{theorem}

The flat objects of $\Conn(X\quot G)$ are precisely the local systems on $X\quot G$ (see Proposition \ref{prop:locsys}). Thus, Theorem \ref{thm:D} is compatible with a result of Biswas, Hogadi and Parameswaran \cite{BHP15}, which says that the fundamental groups of $X$ and $X\quot G$ are isomorphic. The analogous problem for numerically flat vector bundles was studied by the author in \cite{Pau26}. It is shown there that over an algebraically closed field of arbitrary characteristic, the rational pullback along $X \dashrightarrow X\quot G$ is a fully faithful exact tensor functor from the category of numerically flat vector bundles on $X\quot G$ to that on $X$ (see \cite[Theorem 1.1]{Pau26}), and that it is an equivalence of categories in characteristic zero (see \cite[Theorem 1.2]{Pau26}). Theorem \ref{thm:D} is a counterpart of this result for vector bundles with holomorphic connections. Since every numerically flat vector bundle on $X$ admits a flat holomorphic connection, it is natural to compare these two results. We show in Proposition \ref{prop:nflat} that the two constructions agree for numerically flat vector bundles. This also gives another proof of essential surjectivity of the rational pullback functor over $\C$ (see Remark \ref{rem:nflat}).

The above results are based on the fact that a bundle with a holomorphic connection is trivial on every rational curve. This fact has been used by many authors; see, for example, \cite{BI07}, \cite{BdS09}, \cite{BM16} and \cite{BS26}. We also use it to prove the following result on the maximal rationally connected fibration.

\begin{theorem}[see Theorem \ref{thm:mrc} and Corollary \ref{cor:atiyah}]\label{thm:E}
Let $X$ be a connected smooth complex projective variety, and let $q : X \dashrightarrow Z$ be its maximal rationally connected fibration, where $Z$ is a smooth projective variety. Then pullback along $q$ gives an equivalence from the category of holomorphic principal $H$-bundles with holomorphic connections on $Z$ to that on $X$. If $H$ is linear algebraic, then a holomorphic principal $H$-bundle on $X$ admitting a holomorphic connection admits a flat holomorphic connection if and only if the corresponding principal $H$-bundle on $Z$ admits a flat holomorphic connection.
\end{theorem}

Atiyah asked whether a holomorphic vector bundle on a compact K\"ahler manifold admitting a holomorphic connection also admits a flat holomorphic connection \cite{Ati57}. Since the variety $Z$ in Theorem \ref{thm:E} is not uniruled \cite[Corollary 1.4]{GHS03}, for smooth projective varieties it is enough to answer this question when the variety is not uniruled. Biswas and Dumitrescu gave an affirmative answer to this question for compact K\"ahler manifolds with vanishing real first Chern class \cite{BD24}. Combining this with Theorem \ref{thm:E}, we get an affirmative answer when $Z$ is bimeromorphic to such a manifold; see Corollary \ref{cor:CY}.

\subsection{Outline of the paper}
In \S\ref{sec:prelim}, we recall the definitions from \cite{BP17} and \cite{BPS17}, study closures of orbits of one dimensional subgroups, and prove two results on extension of holomorphic connections. In \S\ref{sec:canonical}, we prove a vanishing theorem for bundle valued holomorphic forms, and use it to prove Theorem \ref{thm:A}. In \S\ref{sec:adapted}, we prove Theorem \ref{thm:B}. In \S\ref{sec:classes}, we study the isotropy representations and the equivariant characteristic classes, and prove Theorem \ref{thm:C}. We study GIT quotients in \S\ref{sec:git}, where we prove Theorem \ref{thm:D} and compare it with the results of \cite{Pau26}. In \S\ref{sec:mrc}, we prove Theorem \ref{thm:E} and discuss the question of Atiyah. 

\section{Preliminaries}\label{sec:prelim}

\subsection{Connections and \texorpdfstring{$G$}{G}-connections}\label{sec:conn}
Let $X$ be a connected complex manifold. Let $H$ be a complex Lie group with Lie algebra $\h$. Let $p : E_H \lra X$ be a holomorphic principal $H$-bundle on $X$, where $H$ acts on $E_H$ from the right. Let $\ad(E_H) = E_H\times^H\h$ be the adjoint bundle of $E_H$, and let $\At(E_H) = (TE_H)/H$ be its Atiyah bundle. They fit into the following exact sequence of holomorphic vector bundles on $X$, known as the {\it Atiyah exact sequence} of $E_H$ (see \cite{Ati57}):
$$0 \lra \ad(E_H) \lra \At(E_H) \stackrel{dp}{\lra} TX \lra 0.$$
Given an open subset $U \subset X$, the sections of $\At(E_H)$ over $U$ are the $H$-invariant vector fields on $p^{-1}(U)$. They are closed under the Lie bracket. A {\it holomorphic connection} on $E_H$ is a holomorphic vector bundle homomorphism $\eta : TX \lra \At(E_H)$ such that $dp\circ\eta = \Id_{TX}$. The curvature of $\eta$ is the holomorphic section $\K(\eta)$ of $\Omega_X^2\otimes\ad(E_H)$ defined by
$$\K(\eta)(u, w) = [\eta(u), \eta(w)] - \eta([u, w]),$$
for all locally defined holomorphic vector fields $u$ and $w$ on $X$.

Given a finite dimensional holomorphic representation $W$ of $H$, we denote by $E_H(W) := E_H\times^HW$ the associated holomorphic vector bundle on $X$, and by $\nabla^\eta$ the holomorphic connection on it induced by $\eta$. For the adjoint representation, considering $\ad(E_H)$ as a subbundle of $\At(E_H)$, we have
\begin{equation}\label{eq:adconn}
\nabla^\eta_w(s) = [\eta(w), s],
\end{equation}
for all locally defined holomorphic vector fields $w$ on $X$ and sections $s$ of $\ad(E_H)$. If $X$ is compact and $E_H$ admits a holomorphic connection, then the set of all holomorphic connections on $E_H$ is a finite dimensional affine space over $H^0(X, \Omega^1_X\otimes\ad(E_H))$.

Let $G$ be a connected complex Lie group, and let $\rho : G\times X \lra X$ be a holomorphic action of $G$ on $X$. For each $v \in \g := \Lie(G)$, let $v' \in H^0(X, TX)$ be the vector field on $X$ defined by $v'(x) = \frac{d}{dt}\big\vert_{t=0}\rho(\exp(tv), x)$. We consider $\g$ with the Lie bracket given by the right invariant vector fields on $G$, so that the map $\g \lra H^0(X, TX)$, $v \longmapsto v'$, is a homomorphism of Lie algebras. Recall that a {\it $G$-connection} on $E_H$ is given by a $\C$-linear map
$$h : \g \lra H^0(X, \At(E_H))$$
such that $dp(h(v)) = v'$, for all $v \in \g$ (see \cite[\S2]{BP17}); in the notation of \cite{BPS17} this is the map $J\circ h$. The curvature of $h$ is the bilinear map $\g\times\g \lra H^0(X, \ad(E_H))$ given by $(u, v) \longmapsto [h(u), h(v)] - h([u, v])$.

By a {\it lift} of the action of $G$ to $E_H$ we mean a holomorphic action $\rho_E : G\times E_H \lra E_H$ of $G$ on $E_H$ that commutes with the action of $H$ on $E_H$ and satisfies $p\circ\rho_E = \rho\circ(\Id_G\times p)$. Such a pair $(E_H, \rho_E)$ is called a {\it $G$-equivariant principal $H$-bundle} on $X$. A lift $\rho_E$ defines a $G$-connection $h_E$ on $E_H$ with zero curvature, where $h_E(v)$ is the vector field on $E_H$ whose flow is given by $\rho_E(\exp(tv))$.

\begin{definition}[{\cite[\S3.1]{BPS17}}]
Let $h$ be a $G$-connection on $E_H$. A holomorphic connection $\eta$ on $E_H$ is said to be {\it adapted} to $h$ if $[h(v), \eta(TX)] \subseteq \eta(TX)$, for all $v \in \g$. It is said to be {\it strongly adapted} to $h$ if it is adapted to $h$, and $h(v) = \eta(v')$, for all $v \in \g$. We say that $\eta$ is (strongly) adapted to a lift $\rho_E$ if it is (strongly) adapted to the associated $G$-connection $h_E$.
\end{definition}

We denote by $i_w$ the contraction with a tangent vector $w$. The following is a reformulation of \cite[Lemma 4.1 and Theorem 4.3]{BPS17}.

\begin{lemma}\label{lem:criterion}
Let $\eta$ be a holomorphic connection on $E_H$, and let $h$ be a $G$-connection on $E_H$. For each $v \in \g$, let $\varphi_h(v) := h(v) - \eta(v') \in H^0(X, \ad(E_H))$. Then $\eta$ is adapted to $h$ if and only if
\begin{equation}\label{eq:moment}
\nabla^\eta(\varphi_h(v)) = i_{v'}\K(\eta), \quad \forall\ v \in \g.
\end{equation}
It is strongly adapted to $h$ if and only if $\varphi_h = 0$ and $i_{v'}\K(\eta) = 0$, for all $v \in \g$.
\end{lemma}

\begin{proof}
Let $w$ be a locally defined holomorphic vector field on $X$. Then by \eqref{eq:adconn} we have
\begin{align*}
[h(v), \eta(w)] - \eta([v', w]) & = [\varphi_h(v), \eta(w)] + \K(\eta)(v', w) \\
& = -\nabla^\eta_w(\varphi_h(v)) + \K(\eta)(v', w).
\end{align*}
Since $dp([h(v), \eta(w)]) = [v', w]$, the vector field $[h(v), \eta(w)]$ is horizontal with respect to $\eta$ if and only if the left side of the above equality vanishes. Hence the result follows.
\end{proof}

\subsection{Meromorphic actions and orbit closures}\label{sec:mero}
Let $G$ be a connected linear algebraic group over $\C$, and let $\overline{G}$ be a smooth projective compactification of $G$. Following \cite{Fuj78}, a holomorphic action $\rho : G\times X \lra X$ on a compact complex manifold $X$ is said to be {\it meromorphic} if $\rho$ extends to a meromorphic map $\overline{G}\times X \dashrightarrow X$. Clearly, an algebraic action on a smooth projective variety is meromorphic. If $X$ is a compact K\"ahler manifold, then the connected component $\Aut^0(X)$ of the automorphism group of $X$ contains a subgroup $L(X)$ which is isomorphic to a linear algebraic group, acts meromorphically on $X$, and is such that $\Aut^0(X)/L(X)$ is a complex torus; see \cite{Fuj78} and \cite{Lie78}.

Let $\rho : G\times X \lra X$ be a meromorphic action on a compact complex manifold $X$. For each $x \in X$, the isotropy subgroup $G_x$ is an algebraic subgroup of $G$. Indeed, if $\Gamma \subset \overline{G}\times X\times X$ is the graph of the meromorphic extension of $\rho$, then $G_x$ is the intersection of $G$ with the closed analytic subset $\{g \in \overline{G} : (g, x, x) \in \Gamma\}$ of $\overline{G}$, which is algebraic by Chow's theorem.

Let $S$ be either $\Ga$ or $\Gm$, considered as an open subset of $\PP^1$ in the usual way. So $\infty \in \PP^1\setminus S$. Let $e_S \in S$ be the neutral element. Let $\lambda : S \lra G$ be a non-constant homomorphism of algebraic groups. Since $\lambda$ extends to a morphism $\PP^1 \lra \overline{G}$, the map $S\times X \lra X$, $(s, x) \longmapsto \rho(\lambda(s), x)$, extends to a meromorphic map
$$\Phi_\lambda : \PP^1\times X \dashrightarrow X.$$

\begin{lemma}\label{lem:orbit}
Let $v \in \Lie(\lambda(S))$.
\begin{enumerate}
\item For each $x \in X$, the map $S \lra X$, $s \longmapsto \rho(\lambda(s), x)$, extends to a holomorphic map $f_x : \PP^1 \lra X$. The vector field $v'$ vanishes at the point $f_x(\infty)$.
\item There is a dense open subset $X_\lambda \subset X$ such that for each $x \in X_\lambda$, the vector bundle $f_x^*TX$ on $\PP^1$ is a direct sum of line bundles of non-negative degrees.
\end{enumerate}
\end{lemma}

\begin{proof}
Let $I \subset \PP^1\times X$ be the locus of indeterminacy of $\Phi_\lambda$. It is a closed analytic subset of codimension at least two, and it is contained in $(\PP^1\setminus S)\times X$. Let $x \in X$. The closure in $\PP^1\times X$ of the graph of the map $S \lra X$, $s \longmapsto \rho(\lambda(s), x)$, is an irreducible component of the fiber over $x$ of the graph of $\Phi_\lambda$. Hence it is a compact irreducible analytic curve. Its projection onto $\PP^1$ is finite and bimeromorphic. Since $\PP^1$ is normal, this projection is an isomorphism, and we get the required extension $f_x$. The action of $S$ on itself by translations extends to an action of $S$ on $\PP^1$ that fixes each point of $\PP^1\setminus S$, and $f_x$ is $S$-equivariant. Therefore, the point $f_x(\infty)$ is fixed by $\lambda(S)$, and hence $v'$ vanishes at $f_x(\infty)$. This proves (i).

Let $X_\lambda \subset X$ be the complement of the image of $I$ under the projection $\PP^1\times X \lra X$. Since $\dim(I) \leq \dim(X) - 1$, by Remmert's proper mapping theorem $X\setminus X_\lambda$ is a nowhere dense closed analytic subset of $X$. Let $x \in X_\lambda$. Then $\Phi_\lambda$ is holomorphic on $\PP^1\times U$, for some open neighborhood $U$ of $x$. For each $w \in T_xX$, the map
$$\PP^1 \lra f_x^*TX, \quad s \longmapsto (d\Phi_\lambda)_{(s, x)}(0, w),$$
is a holomorphic section of $f_x^*TX$ whose value at $e_S$ is $w$. Therefore, $f_x^*TX$ is generated at $e_S$ by its global sections. By Grothendieck's theorem, $f_x^*TX$ is a direct sum of line bundles. Then each of these line bundles admits a global section that is non-zero at $e_S$, and hence it has non-negative degree. This proves (ii).
\end{proof}

\begin{remark}\label{rem:span}
The Lie algebra $\g$ is spanned by the subspaces $\Lie(\lambda(S))$, where $\lambda$ varies over all homomorphisms as above. Indeed, $\g$ is the direct sum of the Lie algebra of the unipotent radical of $G$ and the Lie algebra of a Levi subgroup of $G$. Each non-zero element of the former is tangent to a subgroup of $G$ isomorphic to $\Ga$. The latter is spanned by the Lie algebra of a maximal torus, which is spanned by the images of the cocharacters, and the root spaces, which are tangent to subgroups isomorphic to $\Ga$.
\end{remark}

The following is a version of Borel's fixed point theorem for meromorphic actions.

\begin{lemma}\label{lem:borel}
Let $B$ be a connected solvable algebraic subgroup of $G$. Then $B$ has a fixed point in $X$. In particular, any torus in $G$ has a fixed point in $X$.
\end{lemma}

\begin{proof}
We use induction on $\dim(B)$. The result is clear if $\dim(B) = 0$. Suppose that $\dim(B) \geq 1$. We claim that there is a connected closed normal subgroup $B'$ of $B$ of codimension one, and a non-constant homomorphism of algebraic groups $\lambda : S \lra B$, where $S$ is either $\Ga$ or $\Gm$, such that $B = B'\lambda(S)$. Write $B = B_u\rtimes T$, where $B_u$ is the unipotent radical of $B$ and $T$ is a maximal torus of $B$. If $T$ is non-trivial, choose a subtorus $T' \subset T$ of codimension one and a homomorphism $\lambda : \Gm \lra T$ with $T = T'\lambda(\Gm)$, and let $B' = B_uT'$. Since $B/B_u$ is commutative, $B'$ is normal in $B$. If $T$ is trivial, then $\Lie(B)$ is nilpotent, and hence it has an ideal $\mathfrak{b}'$ of codimension one. Then we take $B' = \exp(\mathfrak{b}')$ and $\lambda(t) = \exp(tv)$, for some $v \in \Lie(B)\setminus\mathfrak{b}'$. This proves the claim.

By induction hypothesis, the closed subset $X^{B'}$ of $X$ consisting of the points fixed by $B'$ is non-empty. Since $B'$ is normal in $B$, the action of $B$ preserves $X^{B'}$. Let $x \in X^{B'}$, and let $f_x : \PP^1 \lra X$ be the map given by $\lambda$ and $x$ as in Lemma \ref{lem:orbit} (i). Then $f_x(S) \subseteq X^{B'}$, and hence $f_x(\infty) \in X^{B'}$. Since $f_x(\infty)$ is also fixed by $\lambda(S)$, it is fixed by $B$.
\end{proof}

\subsection{Connections on the projective line}
The following well known facts play an important role in this article.

\begin{lemma}\label{lem:P1}
\begin{enumerate}
\item Let $E_H$ be a holomorphic principal $H$-bundle on $\PP^1$, and let $\eta$ be a holomorphic connection on $E_H$. Then $(E_H, \eta)$ is isomorphic to the trivial principal $H$-bundle on $\PP^1$ equipped with the trivial connection.
\item Any holomorphic map from $\PP^1$ to $H$ is constant.
\end{enumerate}
\end{lemma}

\begin{proof}
Since $\Omega^2_{\PP^1} = 0$, the connection $\eta$ is flat. Since $\PP^1$ is simply connected, part (i) follows. Let $u : \PP^1 \lra H$ be a holomorphic map. Since the holomorphic tangent bundle $TH$ of $H$ is trivial and $T\PP^1$ has positive degree, the differential $T\PP^1 \lra u^*TH$ of $u$ is zero. Hence $u$ is constant.
\end{proof}

\subsection{Extension of connections}\label{sec:ext}
Given a complex manifold $M$, let $\Conn_H(M)$ be the category whose objects are pairs $(E_H, \eta)$ consisting of a holomorphic principal $H$-bundle $E_H$ on $M$ and a holomorphic connection $\eta$ on $E_H$. A morphism from $(E_H, \eta)$ to $(E'_H, \eta')$ in $\Conn_H(M)$ is a holomorphic isomorphism $E_H \lra E'_H$ of principal $H$-bundles over $\Id_M$ that takes $\eta$ to $\eta'$. We call such an isomorphism {\it parallel}. Similarly, let $\Conn(M)$ be the category whose objects are pairs $(E, \nabla)$ consisting of a holomorphic vector bundle $E$ on $M$ and a holomorphic connection $\nabla$ on $E$, and whose morphisms are $\OO_M$-module homomorphisms that commute with the connections. Note that $\Conn(M)$ admits tensor products and duals.

\begin{lemma}\label{lem:parallel}
Let $M$ be a complex manifold, and let $A$ be a nowhere dense closed analytic subset of $M$.
\begin{enumerate}
\item Let $(E_H, \eta)$ and $(E'_H, \eta')$ be two objects of $\Conn_H(M)$. Then any parallel isomorphism between their restrictions to $M\setminus A$ extends uniquely to a parallel isomorphism over $M$.
\item Let $(V, \nabla)$ be an object of $\Conn(M)$. Then any $\nabla$-parallel section of $V$ over $M\setminus A$ extends uniquely to a $\nabla$-parallel section of $V$ over $M$.
\end{enumerate}
\end{lemma}

\begin{proof}
We prove (i). The proof of (ii) is similar. Since uniqueness is clear, the question is local. Let $a \in A$. Since $A$ is nowhere dense, there is a holomorphic coordinate chart around $a$ of the form $\Delta_1\times\Delta'$, where $\Delta_1 \subset \C$ is a disc and $\Delta'$ is a polydisc, and a point $c \in \Delta_1$ such that $(\{c\}\times\Delta')\cap A = \emptyset$. Choose holomorphic sections of $E_H$ and $E'_H$ over $\{c\}\times\Delta'$, and extend them to $\Delta_1\times\Delta'$ by parallel transport along the discs $\Delta_1\times\{x'\}$, $x' \in \Delta'$. With respect to the trivializations given by these sections, a parallel isomorphism over $(\Delta_1\times\Delta')\setminus A$ is given by a holomorphic map
$$u : (\Delta_1\times\Delta')\setminus A \lra H$$
that is locally constant along the discs $\Delta_1\times\{x'\}$. For each $x' \in \Delta'$, the set $A\cap(\Delta_1\times\{x'\})$ is a discrete subset of $\Delta_1\times\{x'\}$, because it does not contain the point $(c, x')$. Therefore, its complement in $\Delta_1\times\{x'\}$ is connected, and hence $u(x_1, x') = u(c, x')$, for all $(x_1, x') \in (\Delta_1\times\Delta')\setminus A$. Then $(x_1, x') \longmapsto u(c, x')$ is the required holomorphic extension of $u$. The extended isomorphism is parallel by continuity.
\end{proof}

When $H$ is linear algebraic, extension of the underlying bundle in the following proposition is due to Buchdahl and Harris \cite{BH99} for vector bundles, and Biswas \cite{Bis11} for principal bundles. We give a direct proof that works for any complex Lie group $H$.

\begin{proposition}\label{prop:codim2}
Let $M$ be a complex manifold, and let $A$ be a closed analytic subset of $M$ of codimension at least two. Then the restriction functor $\Conn_H(M) \lra \Conn_H(M\setminus A)$ is an equivalence of categories.
\end{proposition}

\begin{proof}
By Lemma \ref{lem:parallel}, the restriction functor is fully faithful, and local extensions of an object of $\Conn_H(M\setminus A)$ glue uniquely. Therefore, we may assume that $M$ is a ball $B$ in $\C^n$. Let $(E_H, \eta)$ be an object of $\Conn_H(B\setminus A)$. It suffices to show that $E_H$ is holomorphically trivial. Indeed, then $\eta$ is given by an $\h$-valued holomorphic $1$-form on $B\setminus A$, which extends to $B$ by Hartogs' theorem.

Fix a point $x_0 \in B\setminus A$, and a point $z_0$ in the fiber $(E_H)_{x_0}$. For each $x \in B\setminus\{x_0\}$, let $D_x$ be the intersection of $B$ with the complex line passing through $x_0$ and $x$. Then $D_x$ is a disc, and $D_x\cap A$ is a discrete subset of $D_x$, because $x_0 \notin A$. In particular, $D_x\setminus A$ is connected. The restriction of $\eta$ to $D_x\setminus A$ is flat, because $D_x$ is one dimensional.

We claim that the restriction of $(E_H, \eta)$ to $D_x\setminus A$ has trivial holonomy. Let $\gamma(t) = x_0 + c(t)(x - x_0)$, $0 \leq t \leq 1$, be a piecewise smooth loop in $D_x\setminus A$ based at $x_0$. For $x_1$ sufficiently close to $x$, the loop $\gamma_{x_1}(t) := x_0 + c(t)(x_1 - x_0)$ lies in $D_{x_1}\setminus A$, and the holonomy of $\eta$ along $\gamma_{x_1}$ depends continuously on $x_1$. The complex lines through $x_0$ that intersect $A$ are parametrized by the image of $A$ under the projection $B\setminus\{x_0\} \lra \PP^{n-1}$. This image has measure zero, because $\dim(A) \leq n - 2$. Therefore, there are points $x_1$ arbitrarily close to $x$ such that $D_{x_1}\cap A = \emptyset$. For such $x_1$, since $D_{x_1}$ is simply connected, the holonomy along $\gamma_{x_1}$ is trivial. Hence by continuity, the holonomy along $\gamma$ is trivial. This proves the claim.

Let $\sigma(x_0) = z_0$. For $x \in B\setminus(A\cup\{x_0\})$, let $\sigma(x) \in (E_H)_x$ be the parallel transport of $z_0$ along a path in $D_x\setminus A$ from $x_0$ to $x$. By the above claim, $\sigma(x)$ is independent of the choice of the path. Let $x_1 \in B\setminus A$. Choose a smooth map $c : [0, 1] \lra \C$ with $c(0) = 0$ and $c(1) = 1$ such that $x_0 + c(t)(x_1 - x_0) \in B\setminus A$, for all $t \in [0, 1]$. Then for all $x$ in a sufficiently small neighborhood of $x_1$, the path $t \longmapsto x_0 + c(t)(x - x_0)$ lies in $B\setminus A$, and $\sigma(x)$ is the value at $t = 1$ of the solution of an ordinary differential equation that depends holomorphically on $x$. Therefore, $\sigma$ is a holomorphic section of $E_H$ over $B\setminus A$. This completes the proof.
\end{proof}

\begin{remark}\label{rem:vector}
Let $f^*$ be a restriction or pullback functor from bundles with holomorphic connections on a connected complex manifold $M'$ to those on a connected complex manifold $M$. If $f^* : \Conn_{\GL_r(\C)}(M') \lra \Conn_{\GL_r(\C)}(M)$ is an equivalence of categories for all $r \geq 1$, then $f^* : \Conn(M') \lra \Conn(M)$ is an equivalence of tensor categories. Indeed, considering frame bundles, we see that the latter functor is essentially surjective. It is faithful, because a parallel section that vanishes at some point is identically zero. Let $(E_1, \nabla_1)$ and $(E_2, \nabla_2)$ be two objects of $\Conn(M')$. A homomorphism $\phi : f^*E_1 \lra f^*E_2$ is parallel if and only if the automorphism $\left(\begin{smallmatrix} \Id & 0 \\ \phi & \Id \end{smallmatrix}\right)$ of $f^*(E_1\oplus E_2)$ is parallel. In that case, this automorphism is the pullback of a parallel automorphism of $E_1\oplus E_2$, whose component from $E_1$ to $E_2$ pulls back to $\phi$. Hence the functor is full.
\end{remark}

\section{Canonical equivariant structure}\label{sec:canonical}

Throughout this section, $X$ is a compact connected complex manifold, $G$ is a connected linear algebraic group over $\C$ acting meromorphically on $X$, and $H$ is a complex Lie group.

\subsection{A vanishing theorem}
Let $E_H$ be a holomorphic principal $H$-bundle on $X$.

\begin{proposition}\label{prop:vanishing}
Suppose that $E_H$ admits a holomorphic connection. Let $W$ be a finite dimensional holomorphic representation of $H$, and let $V := E_H(W)$ be the associated holomorphic vector bundle on $X$. Then for any integer $k \geq 1$, any $\alpha \in H^0(X, \Omega_X^k\otimes V)$ and any $v \in \g$, we have
$$i_{v'}\alpha = 0 \ \text{ in }\ H^0(X, \Omega_X^{k-1}\otimes V).$$
\end{proposition}

\begin{proof}
By Remark \ref{rem:span}, we may assume that $v \in \Lie(\lambda(S))$, for some $\lambda : S \lra G$ as in \S\ref{sec:mero}. Let $X_\lambda$ be as in Lemma \ref{lem:orbit} (ii). Let $x \in X_\lambda$, and consider the map $f_x : \PP^1 \lra X$. Since the principal $H$-bundle $f_x^*E_H$ on $\PP^1$ admits a holomorphic connection, it is holomorphically trivial by Lemma \ref{lem:P1} (i). Hence the vector bundle $f_x^*V$ is holomorphically trivial. On the other hand, $f_x^*\Omega_X^{k-1}$ is the dual of $\bigwedge^{k-1}(f_x^*TX)$, and hence it is a direct sum of line bundles of non-positive degrees by Lemma \ref{lem:orbit} (ii). Therefore, $f_x^*(\Omega_X^{k-1}\otimes V)$ is a direct sum of line bundles of non-positive degrees. So any global section of it that vanishes at some point of $\PP^1$ is identically zero. Since $v'$ vanishes at $f_x(\infty)$ by Lemma \ref{lem:orbit} (i), the section $f_x^*(i_{v'}\alpha)$ vanishes at $\infty$. Therefore, $f_x^*(i_{v'}\alpha) = 0$. Since $f_x(e_S) = x$, we conclude that $i_{v'}\alpha$ vanishes at each point $x$ of the dense subset $X_\lambda$ of $X$. Hence the result follows.
\end{proof}

\subsection{Existence and uniqueness}
We now prove the main result of this section.

\begin{theorem}\label{thm:canonical}
Let $E_H$ be a holomorphic principal $H$-bundle on $X$ that admits a holomorphic connection.
\begin{enumerate}
\item There is a unique lift $\rho_{\can} : G\times E_H \lra E_H$ of the action of $G$ on $X$ to $E_H$ such that some holomorphic connection on $E_H$ is strongly adapted to $\rho_{\can}$.
\item Every holomorphic connection on $E_H$ is strongly adapted to $\rho_{\can}$.
\item For each $x \in X$, the isotropy subgroup $G_x$ acts trivially on $(E_H)_x$ via $\rho_{\can}$.
\item The action $\rho_{\can}$ commutes with all holomorphic automorphisms of $E_H$ over $\Id_X$.
\end{enumerate}
\end{theorem}

\begin{proof}
Let $\eta$ be a holomorphic connection on $E_H$. Then any other holomorphic connection on $E_H$ is of the form $\eta + \alpha$, for some $\alpha \in H^0(X, \Omega_X^1\otimes\ad(E_H))$. It follows from Proposition \ref{prop:vanishing}, applied to the adjoint representation of $H$, that $\alpha(v') = 0$, for all $v \in \g$. Therefore, the element
$$h_{\can}(v) := \eta(v') \in H^0(X, \At(E_H))$$
does not depend on the choice of the holomorphic connection $\eta$ on $E_H$. It also follows from Proposition \ref{prop:vanishing} that
\begin{equation}\label{eq:iK}
i_{v'}\K(\eta) = 0, \quad \forall\ v \in \g.
\end{equation}
In particular, for all $u, v \in \g$, we have
$$[h_{\can}(u), h_{\can}(v)] = \eta([u', v']) + \K(\eta)(u', v') = h_{\can}([u, v]).$$
Therefore, $h_{\can}$ is a homomorphism from $\g$ to the Lie algebra of $H$-invariant holomorphic vector fields on $E_H$. The vector field $h_{\can}(v)$ is the horizontal lift of the complete vector field $v'$ with respect to $\eta$. Hence $h_{\can}(v)$ is complete, because its integral curves are the horizontal lifts of the integral curves of $v'$. Let $\widetilde{G} \lra G$ be the universal cover of $G$. By a theorem of Palais \cite{Pal57}, there is a holomorphic action $\widetilde{\rho}$ of $\widetilde{G}$ on $E_H$ such that $h_{\can}(v)$ is the vector field on $E_H$ given by $v$, for all $v \in \g$. It commutes with the action of $H$ on $E_H$, and lifts the action of $\widetilde{G}$ on $X$.

We now show that the kernel $\pi_1(G)$ of the homomorphism $\widetilde{G} \lra G$ acts trivially on $E_H$. Let $T$ be a maximal torus of $G$, and let $L$ be a Levi subgroup of $G$ containing $T$. Since $G$ is homotopy equivalent to $L$, and the quotient of $L$ by a Borel subgroup is simply connected, the natural homomorphism $\pi_1(T) \lra \pi_1(G)$ is surjective. Therefore, it is enough to consider the elements $\gamma \in \pi_1(G)$ given by the loops $t \longmapsto \lambda(\exp(2\pi\sqrt{-1}t))$, $0 \leq t \leq 1$, where $\lambda : \Gm \lra T$ is a non-constant homomorphism. Let $x \in X$ and $z \in (E_H)_x$. Then by construction, $\widetilde{\rho}(\gamma, z)$ is the parallel transport of $z$ with respect to $\eta$ along the loop $t \longmapsto f_x(\exp(2\pi\sqrt{-1}t))$, where $f_x : \PP^1 \lra X$ is the map given by $\lambda$ and $x$ as in Lemma \ref{lem:orbit} (i). Since $f_x^*(E_H, \eta)$ is trivial by Lemma \ref{lem:P1} (i), we have $\widetilde{\rho}(\gamma, z) = z$. Therefore, $\widetilde{\rho}$ descends to a holomorphic action $\rho_{\can}$ of $G$ on $E_H$, and the $G$-connection associated to $\rho_{\can}$ is $h_{\can}$. Now by \eqref{eq:iK} and Lemma \ref{lem:criterion}, every holomorphic connection on $E_H$ is strongly adapted to $\rho_{\can}$. This proves (ii) and the existence part of (i).

Let $\rho'$ be a lift of the action of $G$ to $E_H$ such that some holomorphic connection $\eta'$ on $E_H$ is strongly adapted to $\rho'$. Then the $G$-connection associated to $\rho'$ is given by $v \longmapsto \eta'(v') = h_{\can}(v)$. Since $G$ is connected, we have $\rho' = \rho_{\can}$. This completes the proof of (i).

To prove (iv), let $\psi$ be a holomorphic automorphism of $E_H$ over $\Id_X$. Then $\psi$ takes $\eta$ to a holomorphic connection $\psi_*\eta$ on $E_H$, and it takes the $\eta$-horizontal lift of $v'$ to the $\psi_*\eta$-horizontal lift of $v'$. Since both of these lifts are equal to $h_{\can}(v)$, the automorphism $\psi$ preserves the vector fields $h_{\can}(v)$, for all $v \in \g$. Since $G$ is connected, $\psi$ commutes with $\rho_{\can}$.

It remains to prove (iii). Let $x \in X$. If $v \in \Lie(G_x)$, then $v'(x) = 0$, and hence $h_{\can}(v)$ vanishes on $(E_H)_x$. Therefore, the connected component $G_x^0$ of the neutral element of $G_x$ acts trivially on $(E_H)_x$. Recall that $G_x$ is an algebraic subgroup of $G$. Let $g \in G_x$, and let $g = su$ be its Jordan decomposition, where $s, u \in G_x$ are the semisimple part and the unipotent part of $g$, respectively. The Zariski closure of the subgroup generated by $u$ is connected, and hence $u \in G_x^0$. The Zariski closure $D$ in $G_x$ of the subgroup generated by $s$ is diagonalizable. So $D = D^0\times F$, where $F$ is a finite group. Since $D^0 \subset G_x^0$, it suffices to show that the elements of $G_x$ of finite order act trivially on $(E_H)_x$.

Let $f \in G_x$ be an element of finite order $m \geq 2$. Since $f$ is a semisimple element of the connected group $G$, it is contained in a maximal torus $T \cong \Gm^r$ of $G$ \cite[Theorem 11.10]{Bor91}. Let $\zeta = \exp(2\pi\sqrt{-1}/m)$. Then $f = (\zeta^{a_1}, \ldots, \zeta^{a_r})$, for some integers $a_1, \ldots, a_r$, and hence $f = \lambda(\zeta)$, where $\lambda : \Gm \lra T$ is the homomorphism defined by $\lambda(s) = (s^{a_1}, \ldots, s^{a_r})$. Let $f_x : \PP^1 \lra X$ be the map given by $\lambda$ and $x$. Since $\lambda(\zeta)$ fixes $x$, we have $f_x(\zeta s) = f_x(s)$, for all $s \in \PP^1$. Therefore, $f_x = g_x\circ p_m$, for some holomorphic map $g_x : \PP^1 \lra X$, where $p_m : \PP^1 \lra \PP^1$ is given by $s \longmapsto s^m$. For $z \in (E_H)_x$, the path $t \longmapsto \rho_{\can}(\lambda(\exp(2\pi\sqrt{-1}t/m)), z)$, $0 \leq t \leq 1$, is the horizontal lift, starting at $z$, of the loop $t \longmapsto g_x(\exp(2\pi\sqrt{-1}t))$. Since $g_x^*(E_H, \eta)$ is trivial by Lemma \ref{lem:P1} (i), this horizontal lift is a loop. Therefore, $\rho_{\can}(f, z) = z$. This completes the proof.
\end{proof}

\begin{definition}\label{def:can}
Let $E_H$ be a holomorphic principal $H$-bundle on $X$ that admits a holomorphic connection. The lift $\rho_{\can}$ in Theorem \ref{thm:canonical} is called the {\it canonical equivariant structure} on $E_H$. If $E$ is a holomorphic vector bundle on $X$ that admits a holomorphic connection, then the canonical equivariant structure on $E$ is the one induced by that on its frame bundle.
\end{definition}

\subsection{Some consequences}

\begin{corollary}\label{cor:sections}
Let $E_H$ be a holomorphic principal $H$-bundle on $X$ that admits a holomorphic connection. Let $V := E_H(W)$ be as in Proposition \ref{prop:vanishing}, equipped with the action of $G$ induced by $\rho_{\can}$. Then $G$ acts trivially on $H^0(X, \Omega_X^k\otimes V)$, for all $k \geq 0$. In particular, if $E$ and $F$ are holomorphic vector bundles on $X$ admitting holomorphic connections, then any holomorphic homomorphism $E \lra F$ is $G$-equivariant with respect to the canonical equivariant structures on $E$ and $F$.
\end{corollary}

\begin{proof}
Let $\eta$ be a holomorphic connection on $E_H$, and let $\nabla := \nabla^\eta$ be the induced connection on $V$. Let $\alpha \in H^0(X, \Omega_X^k\otimes V)$ and $v \in \g$. Since $h_{\can}(v)$ is the $\eta$-horizontal lift of $v'$, the infinitesimal action of $v$ on $\alpha$ is given by the Cartan formula
$$v\cdot\alpha = d^\nabla(i_{v'}\alpha) + i_{v'}(d^\nabla\alpha),$$
where the first term is zero if $k = 0$. Then $v\cdot\alpha = 0$ by Proposition \ref{prop:vanishing}. Since $G$ is connected, the first part follows. To prove the second part, consider the holomorphic principal bundle on $X$ given by the pairs of frames of $E$ and $F$. By uniqueness in Theorem \ref{thm:canonical} (i), its canonical equivariant structure induces the canonical equivariant structures on $E$ and $F$. Now apply the first part with $k = 0$ to the associated vector bundle $\Hom(E, F)$.
\end{proof}

Let $(E_H, \rho_E)$ be a $G$-equivariant principal $H$-bundle on $X$, and let $\beta : \pr_X^*E_H \lra \rho^*E_H$ be the isomorphism of principal $H$-bundles on $G\times X$ given by $\rho_E$, where $\pr_X : G\times X \lra X$ is the projection. Restricting to the submanifolds $\{g\}\times X$ and $G\times\{x\}$ of $G\times X$, it follows from \cite[Proposition 3.2]{BPS17} that a holomorphic connection $\eta$ on $E_H$ is strongly adapted to $\rho_E$ if and only if $\beta$ takes $\pr_X^*\eta$ to $\rho^*\eta$. Thus, a triple $(E_H, \rho_E, \eta)$, with $\eta$ strongly adapted to $\rho_E$, is a principal $H$-bundle with a holomorphic connection on $X$ together with a descent datum to the quotient stack $[X/G]$; compare with \cite{BN14} and \cite{BCKN23}. We denote by $\Conn_H([X/G])$ the category of such triples, where the morphisms are the $G$-equivariant parallel isomorphisms. Then Theorem \ref{thm:canonical} can be restated as follows.

\begin{corollary}\label{cor:stack}
The forgetful functor $$\Conn_H([X/G]) \lra \Conn_H(X), \quad (E_H, \rho_E, \eta) \longmapsto (E_H, \eta),$$ is an equivalence of categories.
\end{corollary}

\begin{proof}
By Theorem \ref{thm:canonical}, this functor is essentially surjective, and $\rho_E = \rho_{\can}$ for each object $(E_H, \rho_E, \eta)$ of $\Conn_H([X/G])$. Since $\rho_{\can}$ is obtained by integrating the horizontal lifts of the vector fields $v'$, any parallel isomorphism is $G$-equivariant. Hence the functor is fully faithful.
\end{proof}

In our situation, \cite[Theorem 4.3]{BPS17} takes the following form.

\begin{corollary}\label{cor:BPS}
Let $E_H$ be a holomorphic principal $H$-bundle on $X$ that admits a holomorphic connection. Then the $G$-connections on $E_H$ are precisely the maps of the form $h_{\can} + \varphi$, where $\varphi : \g \lra H^0(X, \ad(E_H))$ is a $\C$-linear map. The curvature of $h_{\can} + \varphi$ is given by
$$(u, v) \longmapsto [\varphi(u), \varphi(v)] - \varphi([u, v]).$$
A holomorphic connection $\eta$ on $E_H$ is adapted to $h_{\can} + \varphi$ if and only if $\varphi(v)$ is $\nabla^\eta$-parallel, for all $v \in \g$.
\end{corollary}

\begin{proof}
The first part is clear. Let $\eta$ be a holomorphic connection on $E_H$. For all $u, v \in \g$, we have $[h_{\can}(u), \varphi(v)] = \nabla^\eta_{u'}(\varphi(v)) = 0$ by \eqref{eq:adconn} and Proposition \ref{prop:vanishing} applied to $\nabla^\eta(\varphi(v)) \in H^0(X, \Omega_X^1\otimes\ad(E_H))$. Since the curvature of $h_{\can}$ is zero, the second part follows. The last part follows from Lemma \ref{lem:criterion} and \eqref{eq:iK}.
\end{proof}

\begin{corollary}\label{cor:almosthom}
Suppose that $G$ has an open orbit in $X$. Then a holomorphic principal $H$-bundle on $X$ admits a holomorphic connection if and only if it is holomorphically trivial.
\end{corollary}

\begin{proof}
Let $(E_H, \eta)$ be an object of $\Conn_H(X)$. Let $Gx_0$ be an open orbit of $G$ in $X$, and fix a point $z_0 \in (E_H)_{x_0}$. By Theorem \ref{thm:canonical} (iii), the map $\rho(g, x_0) \longmapsto \rho_{\can}(g, z_0)$ is a well-defined holomorphic section of $E_H$ over $Gx_0$. Since $\eta$ is strongly adapted to $\rho_{\can}$, this section is $\eta$-horizontal. So it gives a parallel isomorphism over $Gx_0$ from the trivial principal $H$-bundle with the trivial connection to $(E_H, \eta)$. Let $A \subset X$ be the set of points where the vector fields $v'$, $v \in \g$, do not generate the tangent space of $X$. Then $A$ is a proper closed analytic subset of $X$, and $X\setminus A$ is the disjoint union of the open orbits of $G$. Since $X\setminus A$ is connected, we have $X\setminus A = Gx_0$. Therefore, the above isomorphism extends to $X$ by Lemma \ref{lem:parallel} (i). The converse is clear.
\end{proof}

We now give some examples to show that the assumptions on $G$ and on its action in Theorem \ref{thm:canonical} are necessary.

\begin{example}\label{ex:nonlinear}
\begin{enumerate}
\item Let $X = \C^2/\Lambda$ be a complex torus of dimension two, and let $G = X$ act on itself by translations. Let $z_1, z_2$ be the coordinate functions on $\C^2$. Given matrices $A_1, A_2 \in M_r(\C)$, consider the holomorphic connection $\nabla = d + A_1dz_1 + A_2dz_2$ on $\OO_X^{\oplus r}$. The horizontal lift of $\partial/\partial z_i$ with respect to $\nabla$ depends on $A_i$. Moreover, the curvature of $\nabla$ is $[A_1, A_2]\,dz_1\wedge dz_2$, and hence by Lemma \ref{lem:criterion}, $\nabla$ is not strongly adapted to any lift of the action of $G$ if $A_1A_2 \neq A_2A_1$. Therefore, Theorem \ref{thm:canonical} fails if $G$ is not linear.
\item Let $X = \C/\Lambda'$ be an elliptic curve, and let $\Gm$ act on $X$ by translations via a surjective holomorphic homomorphism $\Gm \lra \C/\Lambda'$. For $a \in \C$, consider the connection $d + a\,dz$ on $\OO_X$. Again, the horizontal lift of $\partial/\partial z$ depends on $a$. Therefore, Theorem \ref{thm:canonical} fails for holomorphic actions of linear algebraic groups that are not meromorphic.
\item Let $\Ga$ act on $X = \C^2$ by $t\cdot(x, y) = (x + t, y)$. The curvature of the holomorphic connection $d + x\,dy$ on $\OO_X$ is $dx\wedge dy$, and its contraction with $\partial/\partial x$ is $dy \neq 0$. Therefore, by Lemma \ref{lem:criterion}, this connection is not strongly adapted to any lift of the action of $\Ga$, whereas the connection $d$ is strongly adapted to the trivial lift; compare with the second example in \cite[\S3.1]{BPS17}. So Theorem \ref{thm:canonical} fails if $X$ is not compact.
\end{enumerate}
\end{example}

\section{Adapted connections on equivariant bundles}\label{sec:adapted}

We continue with the notations and assumptions of \S\ref{sec:canonical}. Let $E_H$ be a holomorphic principal $H$-bundle on $X$ that admits a holomorphic connection.

\subsection{Equivariant structures on a given bundle}
Let $\Aut(E_H)$ be the group of holomorphic automorphisms of $E_H$ over $\Id_X$. Since $X$ is compact, it is a complex Lie group with Lie algebra $H^0(X, \ad(E_H))$; see \cite{Mor58}.

\begin{proposition}\label{prop:class}
The map $\chi \longmapsto \rho_{\can}\cdot\chi$, where $(\rho_{\can}\cdot\chi)(g) := \rho_{\can}(g)\circ\chi(g)$, for all $g \in G$, is a bijection from the set of holomorphic group homomorphisms $\chi : G \lra \Aut(E_H)$ onto the set of lifts of the action of $G$ to $E_H$.
\end{proposition}

\begin{proof}
Let $\chi : G \lra \Aut(E_H)$ be a holomorphic group homomorphism. Since $\rho_{\can}(g)$ commutes with $\Aut(E_H)$ by Theorem \ref{thm:canonical} (iv), $\rho_{\can}\cdot\chi$ is a lift of the action of $G$ to $E_H$. Conversely, let $\rho_E$ be a lift of the action of $G$ to $E_H$. For each $g \in G$, let $\chi(g) := \rho_{\can}(g)^{-1}\circ\rho_E(g)$. This is an element of $\Aut(E_H)$ which depends holomorphically on $g$. Again by Theorem \ref{thm:canonical} (iv), for all $g, g' \in G$, we have
$$\chi(gg') = \rho_{\can}(g')^{-1}\circ\rho_{\can}(g)^{-1}\circ\rho_E(g)\circ\rho_E(g') = \rho_{\can}(g')^{-1}\circ\chi(g)\circ\rho_E(g') = \chi(g)\circ\chi(g').$$
Hence the result follows.
\end{proof}

\subsection{Criterion for existence of adapted connections}
Let $\rho_E = \rho_{\can}\cdot\chi$ be a lift of the action of $G$ to $E_H$ as in Proposition \ref{prop:class}. The associated $G$-connection on $E_H$ is $h_{\can} + \chi_*$, where $\chi_* : \g \lra H^0(X, \ad(E_H))$ is the differential of $\chi$. Let $\A$ be the affine space of all holomorphic connections on $E_H$. Then $G$ acts holomorphically on $\A$ by affine transformations via $\rho_E$, and by \cite[Proposition 3.1]{BPS17}, a holomorphic connection $\eta \in \A$ is adapted to $\rho_E$ if and only if it is fixed by this action. Since $\rho_{\can}(G)$ acts trivially on $\A$ by Theorem \ref{thm:canonical} (ii), the action of $G$ on $\A$ is given by $(g, \eta) \longmapsto \chi(g)_*\eta$.

Fix $\eta_0 \in \A$. Then the map
\begin{equation}\label{eq:cocycle}
G \lra H^0(X, \Omega_X^1\otimes\ad(E_H)), \quad g \longmapsto \chi(g)_*\eta_0 - \eta_0,
\end{equation}
is a holomorphic $1$-cocycle, where $G$ acts on $H^0(X, \Omega_X^1\otimes\ad(E_H))$ via $\chi$. Let
$$\theta(\rho_E) \in H^1(G, H^0(X, \Omega_X^1\otimes\ad(E_H)))$$
be the class of this cocycle in the holomorphic group cohomology. It does not depend on the choice of $\eta_0$.

\begin{theorem}\label{thm:adapted}
Let $\rho_E = \rho_{\can}\cdot\chi$ be a lift of the action of $G$ to $E_H$.
\begin{enumerate}
\item The following are equivalent.
\begin{enumerate}[label=\textup{(\alph*)}]
\item $E_H$ admits a holomorphic connection strongly adapted to $\rho_E$.
\item Every holomorphic connection on $E_H$ is strongly adapted to $\rho_E$.
\item The homomorphism $\chi$ is trivial.
\end{enumerate}
\item Let $\eta$ be a holomorphic connection on $E_H$. Then the following are equivalent.
\begin{enumerate}[label=\textup{(\alph*)}]
\item $\eta$ is adapted to $\rho_E$.
\item $\chi_*(v)$ is $\nabla^\eta$-parallel, for all $v \in \g$.
\item $\chi(g)_*\eta = \eta$, for all $g \in G$.
\end{enumerate}
\item $E_H$ admits a holomorphic connection adapted to $\rho_E$ if and only if $\theta(\rho_E) = 0$.
\item Let $U$ be the unipotent radical of $G$. Then $E_H$ admits a holomorphic connection adapted to $\rho_E$ if and only if it admits a holomorphic connection adapted to $\rho_E\vert_U$. In particular, if $G$ is reductive, then $E_H$ admits a holomorphic connection adapted to $\rho_E$.
\end{enumerate}
\end{theorem}

\begin{proof}
Part (i) follows from Theorem \ref{thm:canonical}. In part (ii), equivalence of (a) and (b) follows from Corollary \ref{cor:BPS}, and equivalence of (a) and (c) follows from the above discussion. Since $\theta(\rho_E) = 0$ if and only if the action of $G$ on $\A$ has a fixed point, part (iii) follows.

To prove part (iv), suppose that $E_H$ admits a holomorphic connection adapted to $\rho_E\vert_U$. In other words, the affine subspace $\A^U$ of $\A$ consisting of the $U$-fixed points is non-empty. Since $U$ is a normal subgroup of $G$, the action of $G$ preserves $\A^U$. Let $L$ be a Levi subgroup of $G$, so that $G = U\rtimes L$. Note that $L$ is connected. Let $K_L$ be a maximal compact subgroup of $L$. For $\eta \in \A^U$, let
$$\eta_1 := \int_{K_L}(k\cdot\eta)\,dk,$$
where $dk$ is the normalized Haar measure on $K_L$. Then $\eta_1 \in \A^U$, and it is fixed by $K_L$. The stabilizer of $\eta_1$ in $L$ is a closed complex Lie subgroup of $L$ containing $K_L$. Since $\Lie(L) = \Lie(K_L) + \sqrt{-1}\,\Lie(K_L)$ and $L$ is connected, this stabilizer is equal to $L$. Therefore, $\eta_1$ is fixed by $G$. The converse is clear.
\end{proof}

\subsection{Algebraic groups that are not linear}
The averaging argument in the proof of Theorem \ref{thm:adapted} (iv) does not use the canonical equivariant structure. We use it to prove the following result, which applies, for example, to semiabelian varieties. Let $G$ be a connected algebraic group over $\C$. Recall that $G = G_{\aff}G_{\ant}$, where $G_{\aff}$ is the largest connected linear algebraic normal subgroup of $G$, and $G_{\ant}$ is the largest anti-affine subgroup of $G$, that is, $H^0(G_{\ant}, \OO_{G_{\ant}}) = \C$; see \cite{Ros56} and \cite{Bri09}.

\begin{proposition}\label{prop:nonlinear}
Let $G$ be a connected algebraic group over $\C$ acting algebraically on a connected smooth complex projective variety $X$. Let $H$ be a linear algebraic group over $\C$, and let $E_H$ be an algebraic principal $H$-bundle on $X$ with an algebraic lift $\rho_E$ of the action of $G$. Suppose that $E_H$ admits a holomorphic connection. Then $E_H$ admits a holomorphic connection adapted to $\rho_E$ if and only if it admits a holomorphic connection adapted to the restriction of $\rho_E$ to the unipotent radical of $G_{\aff}$. In particular, $E_H$ admits a holomorphic connection adapted to $\rho_E$ if $G_{\aff}$ is reductive.
\end{proposition}

\begin{proof}
The holomorphic connections on $E_H$ form an affine subspace $\A$ of the finite dimensional $\C$-vector space $H^0(X, \Hom(TX, \At(E_H)))$, and all of them are algebraic by the GAGA principle. Since $\Hom(TX, \At(E_H))$ is an algebraic vector bundle on $X$ with an algebraic lift of the action of $G$, the group $G$ acts on this vector space via an algebraic homomorphism to its general linear group. The restriction of this homomorphism to $G_{\ant}$ is trivial, because all regular functions on $G_{\ant}$ are constant. Since $G = G_{\aff}G_{\ant}$, a point of $\A$ is fixed by $G$ if and only if it is fixed by $G_{\aff}$. Now the result follows from the averaging argument in the proof of Theorem \ref{thm:adapted} (iv) applied to $G_{\aff}$.
\end{proof}

\subsection{An equivariant bundle that does not admit any adapted connection}
The following example shows that the assumption that $G$ is reductive in Theorem \ref{thm:adapted} (iv) cannot be dropped.

\begin{example}\label{ex:unipotent}
Let $C$ be a compact connected Riemann surface of genus $g \geq 3$. Fix a point $c \in C$, and let $\LL = \OO_C(c)$. By Serre duality, we have
$$\dim H^1(C, \LL^{\otimes 2}) = \dim H^0(C, K_C\otimes\OO_C(-2c)) \geq g - 2 > 0.$$
Therefore, there is a non-split short exact sequence of holomorphic vector bundles on $C$
\begin{equation}\label{eq:ext}
0 \lra \LL \lra V \lra \LL^{-1} \lra 0.
\end{equation}
We claim that $V$ is indecomposable. Suppose on the contrary that $V = A\oplus B$, where $A$ and $B$ are line bundles with $\deg(A) \geq \deg(B)$. Since $\deg(V) = 0$, we have $\deg(B) \leq 0 < \deg(\LL)$. Therefore, the composition $\LL \lra V \lra B$ is zero, and hence $\LL \subseteq A$. Since $V/\LL$ is torsion free, we have $\LL = A$. This gives a splitting of \eqref{eq:ext}, which is a contradiction. Since $V$ is indecomposable of degree $0$, by a theorem of Atiyah and Weil it admits a holomorphic connection; see \cite{Ati57} and \cite{Wei38}.

Let $s \in H^0(C, \LL^{\otimes 2})$ be the square of the canonical section of $\OO_C(c)$, and let $N \in H^0(C, \End(V))$ be the composition
$$V \lra \LL^{-1} \stackrel{s}{\lra} \LL \lra V.$$
Then $N \neq 0$, $N^2 = 0$ and $N(c) = 0$. Since a parallel section of a vector bundle with connection that vanishes at some point is identically zero, there is no holomorphic connection on $V$ for which $N$ is parallel.

Now consider the action of $G = \Ga$ on $X = \PP^1\times C$, where $\Ga$ acts on $\PP^1 = \C\cup\{\infty\}$ by translations and on $C$ trivially. Let $\pr_C : X \lra C$ be the projection, and let $E = \pr_C^*V$. Then $E$ admits a holomorphic connection, and its canonical equivariant structure $\rho_{\can}$ is the natural one on the pullback $\pr_C^*V$. Consider the lift
$$\rho_E(t) := \rho_{\can}(t)\circ\exp(t\pr_C^*N), \quad \forall\ t \in \Ga,$$
of the action of $\Ga$ to $E$. Suppose that $\nabla$ is a holomorphic connection on $E$ adapted to $\rho_E$. Then $\pr_C^*N$ is $\nabla$-parallel by Theorem \ref{thm:adapted} (ii). Restricting $\nabla$ to $\{0\}\times C$, we get a holomorphic connection on $V$ for which $N$ is parallel, which is a contradiction. Therefore, $E$ admits a holomorphic connection, but it does not admit any holomorphic connection adapted to $\rho_E$.
\end{example}

\section{Isotropy representations and equivariant characteristic classes}\label{sec:classes}

Throughout this section, $X$, $G$ and $H$ are as in \S\ref{sec:canonical}, and $(E_H, \rho_E)$ is a $G$-equivariant holomorphic principal $H$-bundle on $X$ that admits a holomorphic connection {\it adapted to $\rho_E$}. By Theorem \ref{thm:adapted} (iv), if $G$ is reductive, then this holds whenever $E_H$ admits a holomorphic connection. As in \S\ref{sec:adapted}, we write $\rho_E = \rho_{\can}\cdot\chi$.

\subsection{Isotropy representations}
Given $z \in E_H$ and $g \in G$, let $c_z(g) \in H$ be the unique element such that $\chi(g)(z) = z\cdot c_z(g)$. Since $\chi(g)$ commutes with the action of $H$ on $E_H$, the map $c_z : G \lra H$ is a holomorphic group homomorphism, and
\begin{equation}\label{eq:conj}
c_{zb}(g) = b^{-1}c_z(g)b, \quad \forall\ b \in H,\ g \in G.
\end{equation}

\begin{lemma}\label{lem:reduction}
Let $\eta$ be a holomorphic connection on $E_H$ adapted to $\rho_E$. Fix $z_0 \in E_H$, and let $\tau := c_{z_0}$. Let $Q \subseteq H$ be the centralizer of $\tau(G)$ in $H$. Then
$$E_Q := \{z \in E_H : c_z = \tau\}$$
is a holomorphic reduction of the structure group of $E_H$ to $Q$, and $\eta$ is induced by a holomorphic connection on $E_Q$.
\end{lemma}

\begin{proof}
Let $z(s)$, $0 \leq s \leq 1$, be an $\eta$-horizontal path in $E_H$ with $z(0) \in E_Q$. Let $g \in G$. By Theorem \ref{thm:adapted} (ii), $\chi(g)$ preserves $\eta$, and hence the path $s \longmapsto \chi(g)(z(s))$ is $\eta$-horizontal. The path $s \longmapsto z(s)\cdot\tau(g)$ is also $\eta$-horizontal. Since both of them start at the same point and lift the same path in $X$, they coincide. Therefore, $c_{z(s)} = \tau$, for all $s \in [0, 1]$. In other words, any $\eta$-horizontal path starting at a point of $E_Q$ lies in $E_Q$. Since $X$ is connected, it follows that $E_Q$ intersects all the fibers of $E_H$. By \eqref{eq:conj}, the action of $Q$ on the fibers of $E_Q \lra X$ is simply transitive. Let $x \in X$ and $z \in (E_Q)_x$. Choose a holomorphic coordinate ball $B$ centered at $x$. Parallel transport of $z$ along the radial lines in $B$ with respect to $\eta$ gives a holomorphic section of $E_H$ over $B$ whose image is contained in $E_Q$. Therefore, $E_Q$ is a holomorphic principal $Q$-bundle on $X$. Since the horizontal paths starting in $E_Q$ remain in $E_Q$, the horizontal subspaces of $\eta$ at the points of $E_Q$ are tangent to $E_Q$. Hence the result follows.
\end{proof}

Given $x \in X$ and $z \in (E_H)_x$, the {\it isotropy representation} of $G_x$ on $(E_H)_x$ is the homomorphism $G_x \lra H$ that sends $g \in G_x$ to the unique element $b \in H$ such that $\rho_E(g, z) = z\cdot b$. Up to conjugation by elements of $H$, it does not depend on the choice of $z$.

\begin{theorem}\label{thm:isotropy}
Let $z_0 \in E_H$, and let $\tau := c_{z_0} : G \lra H$.
\begin{enumerate}
\item The conjugacy class of $\tau$ under the action of $H$ does not depend on the choice of $z_0$.
\item For each $x \in X$, the isotropy representation of $G_x$ on $(E_H)_x$ is conjugate to $\tau\vert_{G_x}$. Up to conjugation by elements of $H$, $\tau$ is the only holomorphic group homomorphism from $G$ to $H$ with this property.
\item $E_H$ admits a holomorphic connection strongly adapted to $\rho_E$ if and only if $\tau$ is trivial.
\end{enumerate}
\end{theorem}

\begin{proof}
Part (i) follows from Lemma \ref{lem:reduction} and \eqref{eq:conj}. Let $x \in X$, $g \in G_x$ and $z \in (E_H)_x$. Then by Theorem \ref{thm:canonical} (iii), we have
$$\rho_E(g, z) = \chi(g)(\rho_{\can}(g, z)) = \chi(g)(z) = z\cdot c_z(g).$$
Therefore, the first statement in (ii) follows from (i). Let $\tau' : G \lra H$ be another holomorphic group homomorphism such that the isotropy representation of $G_x$ on $(E_H)_x$ is conjugate to $\tau'\vert_{G_x}$, for all $x \in X$. Let $B$ be a Borel subgroup of $G$. By Lemma \ref{lem:borel}, there is a point $x \in X$ with $B \subseteq G_x$. Then $\tau\vert_B$ and $\tau'\vert_B$ are conjugate by an element of $H$. Therefore, replacing $\tau'$ by a conjugate, we may assume that $\tau\vert_B = \tau'\vert_B$. Then
$$G/B \lra H, \quad gB \longmapsto \tau(g)\tau'(g)^{-1},$$
is a well-defined holomorphic map. Since $G/B$ is a smooth projective rational variety, any two general points of $G/B$ are contained in the image of a morphism $\PP^1 \lra G/B$. Hence the above map is constant by Lemma \ref{lem:P1} (ii). Therefore, $\tau' = \tau$. Part (iii) follows from Theorem \ref{thm:adapted} (i), because $\chi$ is trivial if and only if $c_z$ is trivial, for all $z \in E_H$.
\end{proof}

\begin{remark}\label{rem:fixedpts}
Theorem \ref{thm:isotropy} gives a necessary condition for existence of a holomorphic connection on an equivariant bundle. For example, let $G$ be reductive, and let $E$ be a $G$-equivariant holomorphic vector bundle on $X$ that admits a holomorphic connection. If $x, y \in X$ are two points fixed by a torus $T \subset G$, then the $T$-modules $E_x$ and $E_y$ are isomorphic. The assumption on existence of an adapted connection is necessary in Theorem \ref{thm:isotropy}. Indeed, in Example \ref{ex:unipotent}, the group $\Ga$ acts trivially on the fiber of $E$ at $(\infty, c)$, but it acts non-trivially on the fiber of $E$ at $(\infty, c')$ if $N(c') \neq 0$.
\end{remark}

\subsection{Equivariant vector bundles}
When $G$ is reductive, the equivariant vector bundles that admit holomorphic connections can be described completely.

\begin{proposition}\label{prop:isotypic}
Suppose that $G$ is reductive. Let $E$ be a $G$-equivariant holomorphic vector bundle on $X$. Then the following are equivalent.
\begin{enumerate}
\item $E$ admits a holomorphic connection.
\item $E$ admits a holomorphic connection adapted to the given equivariant structure.
\item There are pairwise non-isomorphic irreducible $G$-modules $V_1, \ldots, V_m$, and holomorphic vector bundles $E_1, \ldots, E_m$ on $X$ admitting holomorphic connections, such that
$$E \cong \bigoplus_{i=1}^m E_i\otimes_{\C}V_i$$
as $G$-equivariant vector bundles, where $E_i$ is equipped with its canonical equivariant structure, for all $i = 1, \ldots, m$.
\end{enumerate}
\end{proposition}

\begin{proof}
Clearly, (iii) implies (i), and (i) implies (ii) by Theorem \ref{thm:adapted} (iv). Suppose that $E$ admits a holomorphic connection $\nabla$ adapted to the given equivariant structure $\rho_E = \rho_{\can}\cdot\chi$. By Theorem \ref{thm:adapted} (ii), $G$ acts on $E$ via $\chi$ by $\nabla$-parallel automorphisms over $\Id_X$. For an irreducible $G$-module $V_i$, the bundle $E_i := \Hom_G(V_i, E)$ of $G$-equivariant homomorphisms, with respect to the action $\chi$, is a direct summand of $\Hom(V_i\otimes_{\C}\OO_X, E)$, and $\nabla$ induces a holomorphic connection $\nabla_i$ on it. Since $G$ is reductive, the evaluation maps give an isomorphism $\bigoplus_iE_i\otimes_{\C}V_i \lra E$, where the direct sum is taken over the finitely many irreducible $G$-modules $V_i$ with $E_i \neq 0$. Since $\rho_{\can}$ commutes with $\chi$, it induces a lift of the action of $G$ to $E_i$, and $\nabla_i$ is strongly adapted to it. By uniqueness in Theorem \ref{thm:canonical} (i), this is the canonical equivariant structure on $E_i$. Since $\rho_E = \rho_{\can}\cdot\chi$, the above isomorphism is $G$-equivariant. This proves (iii).
\end{proof}

\subsection{Equivariant characteristic classes}
In this subsection, we assume that $X$ is K\"ahler and that $H$ is linear algebraic. Let $K$ be a maximal compact subgroup of $G$, and let $\kk = \Lie(K)$. Since $G/K$ is contractible, we have $H^*_G(X, \C) = H^*_K(X, \C)$. By a theorem of Cartan, this is the cohomology of the complex $\left((\Sym(\kk^*)\otimes\Omega^*(X))^K, D\right)$, where
$$(D\alpha)(v) = d(\alpha(v)) - i_{v'}(\alpha(v)), \quad \forall\ v \in \kk;$$
see \cite{AB84} and \cite[Chapter 7]{BGV92}. For $P \in \Sym^k(\h^*)^H$, let $c_P \in H^{2k}(BH, \C)$ be its image under the Chern--Weil homomorphism, and let $c_P^G(E_H) \in H^{2k}_G(X, \C)$ be the corresponding equivariant characteristic class of $E_H$.

The following lemma is essentially due to Atiyah \cite[Theorem 6]{Ati57}. We include a proof, because we do not assume that the structure group is reductive.

\begin{lemma}\label{lem:atiyah}
Let $Q$ be a linear algebraic group over $\C$ with Lie algebra $\q$. Let $F_Q$ be a holomorphic principal $Q$-bundle on $X$, and let $\eta$ be a holomorphic connection on $F_Q$. Then for any $i \geq 1$ and $P \in \Sym^i(\q^*)^Q$, we have $P(\K(\eta)) = 0$ in $H^0(X, \Omega_X^{2i})$.
\end{lemma}

\begin{proof}
Let $Q_u$ be the unipotent radical of $Q$, and let $M$ be a Levi subgroup of $Q$, so that $Q = Q_u\rtimes M$; see \cite{Mos56}. Then $F_M := F_Q/Q_u$ is a holomorphic principal $M$-bundle on $X$. Since $Q/M$ is contractible, $F_Q$ admits a $C^\infty$ reduction of the structure group to $M$, and the resulting $C^\infty$ principal $M$-bundle is isomorphic to $F_M$. Therefore, the characteristic class $c_P(F_Q) \in H^{2i}(X, \C)$ is equal to the characteristic class of $F_M$ given by $P\vert_{\Lie(M)}$. Since $M$ is reductive, $F_M$ admits a $C^\infty$ reduction of the structure group to a maximal compact subgroup of $M$, and the curvature of the associated Chern connection on $F_M$ is of type $(1, 1)$. Hence $c_P(F_Q)$ is represented by a closed form of type $(i, i)$. On the other hand, up to a non-zero constant factor, $c_P(F_Q)$ is represented by the holomorphic $2i$-form $P(\K(\eta))$. Since $H^{i, i}(X)\cap H^{2i, 0}(X) = 0$, the form $P(\K(\eta))$ is exact. Since $X$ is a compact K\"ahler manifold, any exact holomorphic form on $X$ is zero. Hence the result follows.
\end{proof}

\begin{theorem}\label{thm:classes}
Let $\tau : G \lra H$ be the homomorphism in Theorem \ref{thm:isotropy}. Then for each $P \in \Sym^k(\h^*)^H$, we have
$$c_P^G(E_H) = a^*(B\tau)^*(c_P),$$
where $a^* : H^*(BG, \C) \lra H^*_G(X, \C)$ is the natural homomorphism. In particular, if $E_H$ admits a holomorphic connection strongly adapted to $\rho_E$, then $c_P^G(E_H) = 0$, for all $k \geq 1$.
\end{theorem}

\begin{proof}
Let $\eta$ be a holomorphic connection on $E_H$ adapted to $\rho_E$. Then $\eta$ together with the holomorphic structure of $E_H$ defines a $K$-invariant $C^\infty$ connection on $E_H$ whose curvature is $\K(\eta)$. For $v \in \kk$, the vertical part of the vector field on $E_H$ given by $v$ is $\chi_*(v)$. Therefore, the equivariant curvature of this connection is given by $v \longmapsto \K(\eta) + \chi_*(v)$. Then, up to a non-zero constant factor that depends only on $k$, the class $c_P^G(E_H)$ is represented by the equivariant differential form
\begin{equation}\label{eq:cartanrep}
v \longmapsto P(\K(\eta) + \chi_*(v)) \in \bigoplus_{i=0}^k H^0(X, \Omega_X^{2i});
\end{equation}
see \cite[Chapter 7]{BGV92} and \cite{BT01}. Note that this form is closed with respect to $D$ by \eqref{eq:moment}.

Fix $z_0 \in E_H$. We may assume that $\tau = c_{z_0}$. Let $Q$ and $E_Q$ be as in Lemma \ref{lem:reduction}, and let $\eta_Q$ be the holomorphic connection on $E_Q$ that induces $\eta$. Note that $Q$ is a linear algebraic group. Considered as an $\h$-valued function on $E_H$, the section $\chi_*(v)$ of $\ad(E_H)$ takes the constant value $\tau_*(v)$ on $E_Q$, where $\tau_* : \g \lra \h$ is the differential of $\tau$. Since $Q$ centralizes $\tau(G)$, the element $\tau_*(v)$ is fixed by the adjoint action of $Q$ on $\h$. Therefore, $P_v(\xi) := P(\xi + \tau_*(v))$, for all $\xi \in \Lie(Q)$, is a $Q$-invariant polynomial on $\Lie(Q)$, and we have
$$P(\K(\eta) + \chi_*(v)) = P_v(\K(\eta_Q)).$$
Applying Lemma \ref{lem:atiyah} to the homogeneous components of $P_v$ of positive degrees, we get
\begin{equation}\label{eq:claim}
P(\K(\eta) + \chi_*(v)) = P_v(0) = P(\tau_*(v)), \quad \forall\ v \in \kk.
\end{equation}

Now consider the trivial principal $H$-bundle $X\times H$ on $X$ equipped with the lift of the action of $G$ defined by $g\cdot(x, b) = (\rho(g, x), \tau(g)b)$. The trivial connection on it is $G$-invariant. As in \eqref{eq:cartanrep}, up to the same constant factor, the class $c_P^G(X\times H)$ is represented by $v \longmapsto P(\tau_*(v))$. Therefore, $c_P^G(E_H) = c_P^G(X\times H)$ by \eqref{eq:claim}. Since the $G$-equivariant principal $H$-bundle $X\times H$ is pulled back from a point, we have $c_P^G(X\times H) = a^*(B\tau)^*(c_P)$. This proves the first part. The second part follows from the first part and Theorem \ref{thm:isotropy} (iii).
\end{proof}

\begin{corollary}\label{cor:tfae}
Suppose that $X$ is K\"ahler and $G$ is reductive. Let $T$ be a maximal torus of $G$. Let $E$ be a $G$-equivariant holomorphic vector bundle on $X$ that admits a holomorphic connection. Then the following are equivalent.
\begin{enumerate}
\item $E$ admits a holomorphic connection strongly adapted to the given equivariant structure.
\item Every holomorphic connection on $E$ is strongly adapted to the given equivariant structure.
\item There is a point $x \in X^T$ such that $T$ acts trivially on $E_x$.
\item The equivariant Chern classes $c_i^G(E) \in H^{2i}_G(X, \C)$ vanish, for all $i \geq 1$.
\end{enumerate}
\end{corollary}

\begin{proof}
Note that $X^T$ is non-empty by Lemma \ref{lem:borel}.

By Theorem \ref{thm:adapted} (i) and Theorem \ref{thm:isotropy} (iii), both (i) and (ii) are equivalent to $\tau$ being trivial. Let $x \in X^T$. Then the $T$-module $E_x$ is given by $\tau\vert_T$ by Theorem \ref{thm:isotropy} (ii). Suppose that $\tau\vert_T$ is trivial. Then $\ker(\tau)$ is a closed normal subgroup of $G$ containing $T$. So it contains all semisimple elements of $G$. Since the semisimple elements are dense in the connected reductive group $G$, the homomorphism $\tau$ is trivial. Therefore, (iii) is equivalent to $\tau$ being trivial.

By Theorem \ref{thm:classes}, (i) implies (iv). Conversely, suppose that (iv) holds. Restricting the equivariant Chern classes of $E$ to $T$ and to a point $x \in X^T$, we see that all the elementary symmetric functions of positive degrees in the weights of $T$ on $E_x$ vanish. Therefore, all the weights of $T$ on $E_x$ are zero, and hence (iii) holds.
\end{proof}

\section{Descent to GIT quotients}\label{sec:git}

\subsection{Set-up}\label{sec:gitsetup}
Let $X$ be a connected smooth complex projective variety with an algebraic action of a connected reductive linear algebraic group $G$ over $\C$. Fix an ample line bundle $\LL$ on $X$ with a $G$-linearization such that the set $X^{\sst}$ of semistable points of $X$ with respect to $\LL$ is non-empty. Let
$$\pi : X^{\sst} \lra Y := X\quot G$$
be the associated GIT quotient; see \cite{MFK94}. Then $\pi$ is a good quotient. In particular, $\pi$ is a surjective affine morphism and $\OO_Y = (\pi_*\OO_{X^{\sst}})^G$. The variety $Y$ is projective and normal, and it has rational singularities by a theorem of Boutot \cite{Bou87}. Let $Y_{\reg}$ be the smooth locus of $Y$. Since $Y$ is normal, we have $\codim_Y(Y\setminus Y_{\reg}) \geq 2$.

\begin{definition}\label{def:connY}
Let $\Conn(Y)$ be the category whose objects are pairs $(F, \nabla_F)$ consisting of an algebraic vector bundle $F$ on $Y$ and a holomorphic connection $\nabla_F$ on $F\vert_{Y_{\reg}}$, and whose morphisms are $\OO_Y$-module homomorphisms that commute with the connections over $Y_{\reg}$.
\end{definition}

Note that $\Conn(Y)$ admits tensor products and duals. If $Y$ is smooth, then it coincides with the category $\Conn(Y)$ defined in \S\ref{sec:ext} by the GAGA principle. In general, let $\Omega_Y^{[1]}$ be the reflexive hull of $\Omega^1_Y$. Then giving $\nabla_F$ is equivalent to giving a $\C$-linear homomorphism of sheaves $F \lra F\otimes\Omega_Y^{[1]}$ satisfying the Leibniz rule.

By Theorem \ref{thm:canonical}, any holomorphic vector bundle $E$ on $X$ that admits a holomorphic connection has the canonical equivariant structure $\rho_{\can}$. Note that $E$ and all its holomorphic connections are algebraic by the GAGA principle.

\begin{lemma}\label{lem:algebraic}
Let $E$ be a vector bundle on $X$ that admits a holomorphic connection. Then the action $\rho_{\can}$ of $G$ on $E$ is algebraic.
\end{lemma}

\begin{proof}
Choose an integer $n$ such that $E\otimes\LL^{\otimes n}$ is generated by its global sections. The action $\rho_{\can}$ together with the $G$-linearization of $\LL$ gives a holomorphic representation of $G$ on the finite dimensional $\C$-vector space $W_n := H^0(X, E\otimes\LL^{\otimes n})$. Let $K$ be a maximal compact subgroup of $G$. The matrix coefficients of $W_n\vert_K$ are restrictions of regular functions on $G$, because $G$ is the complexification of $K$. Since a holomorphic function on $G$ is determined by its restriction to $K$, the representation $W_n$ is algebraic. The evaluation homomorphism $W_n\otimes_{\C}\LL^{\otimes(-n)} \lra E$ is surjective and $G$-equivariant, and the action of $G$ on $W_n\otimes_{\C}\LL^{\otimes(-n)}$ is algebraic. Hence the result follows.
\end{proof}

\subsection{Equivalence of categories}

\begin{theorem}\label{thm:git}
Let $(E, \nabla)$ be an object of $\Conn(X)$. Consider $E$ with its canonical equivariant structure. Then we have the following.
\begin{enumerate}
\item The sheaf $F := (\pi_*(E\vert_{X^{\sst}}))^G$ is a vector bundle on $Y$, and the natural homomorphism $\pi^*F \lra E\vert_{X^{\sst}}$ is an isomorphism.
\item There is a unique holomorphic connection $\nabla^\pi$ on $F\vert_{Y_{\reg}}$ whose pullback to $\pi^{-1}(Y_{\reg})$ is the restriction of $\nabla$.
\item The functor
$$\mathbf{R} : \Conn(X) \lra \Conn(Y), \quad (E, \nabla) \longmapsto (F, \nabla^\pi),$$
is an equivalence of tensor categories.
\item The connection $\nabla$ is flat if and only if $\nabla^\pi$ is flat.
\end{enumerate}
\end{theorem}

\begin{proof}
(i) By Lemma \ref{lem:algebraic}, $E\vert_{X^{\sst}}$ is an algebraic $G$-equivariant vector bundle on $X^{\sst}$. By Theorem \ref{thm:canonical} (iii), for each $x \in X^{\sst}$ the isotropy subgroup $G_x$ acts trivially on $E_x$. Therefore, by Kempf's descent lemma \cite[Th\'eor\`eme 2.3]{DN89} (see also \cite{Nev08}), $E\vert_{X^{\sst}}$ descends to a vector bundle on $Y$. In other words, $F$ is a vector bundle on $Y$, and the natural homomorphism $\pi^*F \lra E\vert_{X^{\sst}}$ is a $G$-equivariant isomorphism.

(ii) Let $U$ be an affine open subset of $Y_{\reg}$ such that $F\vert_U$ admits a frame $e$. Then $\pi^*e$ is a $G$-invariant frame of $E$ over the smooth affine variety $\pi^{-1}(U)$. Since $\nabla$ is algebraic, we can write $\nabla(\pi^*e) = \pi^*e\cdot B$, for some matrix $B$ of algebraic $1$-forms on $\pi^{-1}(U)$. Since both $\nabla$ and $\pi^*e$ are $G$-invariant, $B$ is $G$-invariant. Since $\nabla$ is strongly adapted to $\rho_{\can}$, the infinitesimal action of $v \in \g$ on the sections of $E$ is given by $\nabla_{v'}$. Therefore, $\nabla_{v'}(\pi^*e) = 0$, and hence $i_{v'}B = 0$, for all $v \in \g$. So the entries of $B$ are $G$-invariant horizontal $1$-forms on $\pi^{-1}(U)$. Since the quotient $U = \pi^{-1}(U)\quot G$ is smooth, by a theorem of Brion \cite{Bri98} we have $B = \pi^*B_U$, for some matrix $B_U$ of algebraic $1$-forms on $U$. Since $\pi$ is dominant, $B_U$ is unique. Then $\nabla^\pi(e) := e\cdot B_U$ defines a connection on $F\vert_U$ whose pullback is $\nabla\vert_{\pi^{-1}(U)}$. By uniqueness, these connections glue together to give the required connection $\nabla^\pi$ on $F\vert_{Y_{\reg}}$.

(iii) Let $\phi : (E_1, \nabla_1) \lra (E_2, \nabla_2)$ be a morphism in $\Conn(X)$. By Corollary \ref{cor:sections}, $\phi$ is $G$-equivariant. Therefore, it induces a homomorphism between the corresponding vector bundles on $Y$, which commutes with the connections over $Y_{\reg}$. Thus $\mathbf{R}$ is a functor. By uniqueness in Theorem \ref{thm:canonical} (i), the canonical equivariant structures are compatible with tensor products and duals. Hence $\mathbf{R}$ is compatible with tensor products and duals.

We now show that $\mathbf{R}$ is fully faithful. Let $(V, \nabla)$ be the internal $\Hom$ of two objects of $\Conn(X)$, and let $(F_V, \nabla^\pi) = \mathbf{R}(V, \nabla)$. It suffices to show that $\pi^*$ gives a bijection from the set of all sections of $F_V$ that are $\nabla^\pi$-parallel over $Y_{\reg}$ onto the set of all $\nabla$-parallel sections of $V$. Let $s$ be a section of $F_V$ that is $\nabla^\pi$-parallel over $Y_{\reg}$. Then the section $\pi^*s$ of $V\vert_{X^{\sst}}$ is $\nabla$-parallel over the dense open subset $\pi^{-1}(Y_{\reg})$ of $X^{\sst}$, and hence it is $\nabla$-parallel over $X^{\sst}$. By Lemma \ref{lem:parallel} (ii), it extends uniquely to a $\nabla$-parallel section of $V$ over $X$. Conversely, any $\nabla$-parallel section of $V$ over $X$ is $G$-invariant by Corollary \ref{cor:sections}. So its restriction to $X^{\sst}$ descends to a section of $F_V$, which is $\nabla^\pi$-parallel over $Y_{\reg}$. Clearly, these two constructions are inverse to each other.

It remains to show that $\mathbf{R}$ is essentially surjective. Let $(F, \nabla_F)$ be an object of $\Conn(Y)$. Since $X$ is smooth and $Y$ is projective, the rational map $X \dashrightarrow Y$ given by $\pi$ is defined on an open subset $X^\circ \subseteq X$ with $X^{\sst} \subseteq X^\circ$ and $\codim_X(X\setminus X^\circ) \geq 2$. Let $q : X^\circ \lra Y$ be the resulting morphism. So $q\vert_{X^{\sst}} = \pi$.

We claim that the connection $q^*\nabla_F$, which is defined on the restriction of $q^*F$ to the dense open subset $q^{-1}(Y_{\reg})$ of $X^\circ$, extends to a holomorphic connection on $q^*F$ over $X^\circ$. Let $U$ be an open subset of $Y$ such that $F\vert_U$ admits a frame $e$. Write $\nabla_F(e) = e\cdot B$, where $B$ is a matrix of holomorphic $1$-forms on $U\cap Y_{\reg}$. Let $\nu : \widetilde{Y} \lra Y$ be a resolution of singularities that is an isomorphism over $Y_{\reg}$. Since $Y$ has rational singularities, by a theorem of Kebekus and Schnell \cite[Corollary 1.8]{KS21}, $\nu^*B$ extends to a matrix $\widetilde{B}$ of holomorphic $1$-forms on $\nu^{-1}(U)$. The rational map $\widetilde{q} : X^\circ \dashrightarrow \widetilde{Y}$ given by $q$ is defined outside a closed subset $A$ of $X^\circ$ of codimension at least two with $A\cap q^{-1}(Y_{\reg}) = \emptyset$. By Hartogs' theorem, the matrix $\widetilde{q}^*\widetilde{B}$ of holomorphic $1$-forms on $q^{-1}(U)\setminus A$ extends to $q^{-1}(U)$. Since this extension coincides with $q^*B$ on $q^{-1}(U\cap Y_{\reg})$, the claim follows.

By Proposition \ref{prop:codim2}, $q^*F$ together with the above connection extends to an object $(E, \nabla)$ of $\Conn(X)$. Let $j : X^\circ \hookrightarrow X$ be the inclusion. Since $\codim_X(X\setminus X^\circ) \geq 2$, the algebraic direct image $j_*(q^*F)$ is a coherent reflexive sheaf on $X$, and the associated analytic sheaf is the sheaf of holomorphic sections of $E$, because both of them are reflexive and they coincide over $X^\circ$. Therefore, by the GAGA principle, the identification of $E\vert_{X^\circ}$ with $q^*F$ is algebraic. We show that $\mathbf{R}(E, \nabla) \cong (F, \nabla_F)$. There are two lifts of the action of $G$ to $E\vert_{X^{\sst}} = \pi^*F$, namely, the restriction of $\rho_{\can}$, and the natural one on the pullback $\pi^*F$. Let $v \in \g$. The infinitesimal action of $v$ given by the first one is $\nabla_{v'}$. Let $e$ be a frame of $F$ over an open subset $U$ of $Y_{\reg}$, and let $B$ be as above. Then $\pi^*e$ is invariant under the second action, and
$$\nabla_{v'}(\pi^*e) = \pi^*e\cdot i_{v'}(\pi^*B) = 0.$$
Therefore, the infinitesimal action of $v$ given by the second one is also $\nabla_{v'}$ over $\pi^{-1}(Y_{\reg})$. Since $G$ is connected and $\pi^{-1}(Y_{\reg})$ is dense in $X^{\sst}$, these two actions coincide. Hence $(\pi_*(E\vert_{X^{\sst}}))^G = F$, and $\nabla^\pi = \nabla_F$ by the uniqueness in (ii).

(iv) The curvature of $\nabla\vert_{\pi^{-1}(Y_{\reg})}$ is the pullback of the curvature of $\nabla^\pi$. Since $\pi$ is dominant and $\pi^{-1}(Y_{\reg})$ is dense in $X$, the result follows.
\end{proof}

Let $\mathbf{S} : \Conn(Y) \lra \Conn(X)$ be the quasi-inverse of $\mathbf{R}$ constructed in the proof of Theorem \ref{thm:git} (iii).

\subsection{Consequences and examples}
It follows from Theorem \ref{thm:git} that $\Conn(X\quot G)$ does not change under variation of GIT quotients. More precisely, we have the following.

\begin{corollary}\label{cor:vgit}
Let $Y_1$ and $Y_2$ be the GIT quotients of $X$ by $G$ with respect to two $G$-linearized ample line bundles on $X$ with non-empty semistable loci. Then there is an equivalence of tensor categories $\Conn(Y_1) \simeq \Conn(Y_2)$ under which flat connections correspond to flat connections. \qed
\end{corollary}

\begin{corollary}\label{cor:gitprincipal}
Let $H$ be a linear algebraic group over $\C$, and let $(E_H, \eta)$ be an object of $\Conn_H(X)$. Then $E_H\vert_{X^{\sst}}$, with its canonical equivariant structure, descends to an algebraic principal $H$-bundle $F_H$ on $Y$, and $\eta$ descends to a holomorphic connection on $F_H\vert_{Y_{\reg}}$.
\end{corollary}

\begin{proof}
By the GAGA principle, $E_H$ is algebraic. For a finite dimensional algebraic representation $W$ of $H$, let $\mathbf{F}(W)$ be the vector bundle on $Y$ underlying $\mathbf{R}(E_H(W), \nabla^\eta)$. By Theorem \ref{thm:git}, this defines a faithful tensor functor $\mathbf{F}$ from the category of finite dimensional algebraic representations of $H$ to the category of vector bundles on $Y$, and the rank of $\mathbf{F}(W)$ is $\dim(W)$. Since $\pi$ is affine and $G$ is reductive, $\mathbf{F}$ is exact. Then by a result of Nori \cite[\S2]{Nor76}, there is an algebraic principal $H$-bundle $F_H$ on $Y$ such that $\mathbf{F}(W) = F_H(W)$, for all $W$, and $\pi^*F_H \cong E_H\vert_{X^{\sst}}$ as $G$-equivariant principal $H$-bundles.

Now fix a faithful representation $W$ of $H$, and consider $\h$ as a subspace of $\End_{\C}(W)$. Let $e$ be a holomorphic section of $F_H$ over an open subset $U$ of $Y_{\reg}$. By Theorem \ref{thm:git} (ii) applied to $E_H(W)$, there is an $\End_{\C}(W)$-valued holomorphic $1$-form $B_U$ on $U$ such that $\pi^*B_U$ is the connection form of $\eta$ with respect to the section $\pi^*e$ of $E_H$ over $\pi^{-1}(U)$. In particular, $\pi^*B_U$ is $\h$-valued. Since $\pi$ is a submersion over a dense open subset of $U$, it follows that $B_U$ is $\h$-valued. Therefore, $\eta$ descends to a holomorphic connection on $F_H\vert_{Y_{\reg}}$.
\end{proof}

We now compare Theorem \ref{thm:git} with the results of \cite{Pau26}. A vector bundle $E$ on a projective variety is said to be {\it numerically flat} if both $E$ and its dual $E^\vee$ are nef. Given a projective variety $T$, let $\NF(T)$ be the category of numerically flat vector bundles on $T$. Let $r : X \dashrightarrow Y$ be the rational map defined by $\pi$. By \cite[Theorem 2.9]{Pau26}, there is an exact tensor functor
$$r^\natural : \NF(Y) \lra \NF(X), \quad F \longmapsto p_*f^*F,$$
known as the {\it rational pullback} along $r$, where $Z$ is any normal projective variety with a projective birational morphism $p : Z \lra X$ such that $r\circ p$ extends to a morphism $f : Z \lra Y$. The functor $r^\natural$ does not depend on the choice of $(Z, p, f)$. By \cite[Theorem 3.7]{Pau26}, it is an equivalence of categories. Moreover, by \cite[Corollary 3.10]{Pau26}, for each $E \in \NF(X)$, the vector bundle $E\vert_{X^{\sst}}$ has a distinguished $G$-linearization for which all the isotropy subgroups act trivially on the fibers. It is the one induced by the natural $G$-linearization of $\pi^*F$, where $F \in \NF(Y)$ is such that $r^\natural F \cong E$.

\begin{proposition}\label{prop:nflat}
Let $E$ be a numerically flat vector bundle on $X$.
\begin{enumerate}
\item $E$ admits a flat holomorphic connection. For any holomorphic connection $\nabla$ on $E$, the vector bundle $F$ on $Y$ underlying $\mathbf{R}(E, \nabla)$ is numerically flat, and $r^\natural F \cong E$.
\item The distinguished $G$-linearization of $E\vert_{X^{\sst}}$ in \cite[Corollary 3.10]{Pau26} is the restriction of the canonical equivariant structure $\rho_{\can}$ on $E$.
\end{enumerate}
\end{proposition}

\begin{proof}
(i) By \cite[Theorem 1.18]{DPS94}, $E$ is semistable and all its Chern classes vanish. Therefore, $E$ admits a flat holomorphic connection by \cite[Corollary 3.10]{Sim92}. Let $\nabla$ be any holomorphic connection on $E$, and let $(F, \nabla^\pi) = \mathbf{R}(E, \nabla)$. Choose a smooth projective variety $Z$ with a projective birational morphism $p : Z \lra X$ such that $r\circ p$ extends to a morphism $f : Z \lra Y$. Since $f$ is dominant and $Z$ is smooth, as in the proof of Theorem \ref{thm:git} (iii) the pullback of $\nabla^\pi$ to $f^{-1}(Y_{\reg})$ extends to a holomorphic connection on $f^*F$. The isomorphism $\pi^*F \lra E\vert_{X^{\sst}}$ in Theorem \ref{thm:git} (i) gives an isomorphism of $f^*F$ with $p^*E$ over $p^{-1}(X^{\sst})$. By the definition of $\nabla^\pi$, this isomorphism is parallel over the dense open subset $p^{-1}(\pi^{-1}(Y_{\reg}))$ of $Z$. Then by Lemma \ref{lem:parallel} we have $f^*F \cong p^*E$ on $Z$. Since $p^*E$ is numerically flat and $f$ is surjective, $F$ is numerically flat; see \cite[Lemma 2.2]{Pau26}. Finally, we have
$$r^\natural F \cong p_*f^*F \cong p_*p^*E \cong E.$$

(ii) Let $\nabla$ and $F$ be as in (i). By construction, the restriction to $X^{\sst}$ of the isomorphism $r^\natural F \cong E$ in (i) is the natural isomorphism $\pi^*F \lra E\vert_{X^{\sst}}$ in Theorem \ref{thm:git} (i), which is $G$-equivariant with respect to the natural $G$-linearization of $\pi^*F$ and the action $\rho_{\can}$ on $E$. Since $r^\natural$ is fully faithful, any other isomorphism $r^\natural F \lra E$ differs from this one by an automorphism of $F$. Since the pullback of an automorphism of $F$ to $\pi^*F$ is $G$-equivariant, the $G$-linearization of $E\vert_{X^{\sst}}$ induced from $\pi^*F$ does not depend on the choice of this isomorphism. Hence the result follows.
\end{proof}

\begin{remark}\label{rem:nflat}
Proposition \ref{prop:nflat} (i) gives another proof of essential surjectivity of $r^\natural$ over $\C$. In \cite{Pau26}, this is deduced from the isomorphism of topological fundamental groups in \cite{BHP15} and the nonabelian Hodge correspondence for projective varieties of klt type \cite{GKPT19}, which are not used here. Instead, we use the nonabelian Hodge correspondence only on the smooth projective variety $X$, together with Theorem \ref{thm:git}. Since $r^\natural$ is fully faithful by \cite[Theorem 2.12]{Pau26}, it follows that $r^\natural$ is an equivalence of categories, and hence the $S$-fundamental group-schemes of $X$ and $Y$ are isomorphic. On the other hand, a vector bundle on $X$ that admits a holomorphic connection need not be numerically flat, and hence Theorem \ref{thm:git} does not follow from \cite{Pau26}. For example, let $C$ and $V$ be as in Example \ref{ex:unipotent}, and let $G = \Gm$ act on $X = \PP^1\times C$ by the standard action on $\PP^1$ and the trivial action on $C$. With respect to a suitable linearization, we have $X^{\sst} = \Gm\times C$ and $X\quot G \cong C$. The pullback of $V$ to $X$ admits a holomorphic connection. However, it is not numerically flat, because $V$ has a line subbundle of positive degree.
\end{remark}

\begin{remark}\label{rem:taut}
An equivariant bundle with an adapted connection need not descend to a bundle with a connection on $X\quot G$, even if the underlying equivariant bundle descends. For example, let $\Gm$ act on $X = \PP^{n+1}$, $n \geq 1$, by
$$t\cdot(x_0 : x_1 : \cdots : x_{n+1}) = (x_0 : tx_1 : \cdots : tx_{n+1}).$$
For a suitable $\Gm$-linearization of $\OO_{\PP^{n+1}}(2)$, the semistable locus consists of the points with $x_0 \neq 0$ and $(x_1, \ldots, x_{n+1}) \neq 0$, on which $\Gm$ acts freely, and the quotient is $\PP^n$. Let $W$ be a one dimensional $\Gm$-module of weight $m \neq 0$. The trivial connection on the $\Gm$-equivariant line bundle $X\times W$ is adapted to the equivariant structure. The restriction of $X\times W$ to $X^{\sst}$ descends to the line bundle $X^{\sst}\times^{\Gm}W$ on $\PP^n$, which is isomorphic to $\OO_{\PP^n}(m)$ or $\OO_{\PP^n}(-m)$. Since its degree is non-zero, it does not admit any holomorphic connection.
\end{remark}

\begin{example}\label{ex:points}
Let $A$ be an abelian variety. Let $G = \SL_2(\C)$ act on $X = (\PP^1)^6\times A$ diagonally on $(\PP^1)^6$, and trivially on $A$. With respect to the $G$-linearized ample line bundle $\OO(1, \ldots, 1)\boxtimes\LL_A$ on $X$, where $\LL_A$ is an ample line bundle on $A$, the GIT quotient is $Y = Y_0\times A$, where $Y_0 := (\PP^1)^6\quot\SL_2(\C)$. The variety $Y_0$ is singular. Indeed, let $x \in (\PP^1)^6$ be a point with three coordinates equal to $0$ and the other three equal to $\infty$. Then $x$ is semistable with closed orbit, its isotropy subgroup is the maximal torus $\Gm \subset \SL_2(\C)$, and the slice representation of $\Gm$ at $x$ is the direct sum of two copies of the character of weight $2$ and two copies of the character of weight $-2$. By Luna's \'etale slice theorem \cite{Lun73}, $Y_0$ is \'etale locally isomorphic to the cone $\{ad = bc\} \subset \C^4$ near the image of $x$. By Theorem \ref{thm:git}, and by Theorem \ref{thm:mrc} below together with Remark \ref{rem:vector}, we have
$$\Conn(Y_0\times A) \simeq \Conn((\PP^1)^6\times A) \simeq \Conn(A).$$
Therefore, any vector bundle with a holomorphic connection on the singular variety $Y_0\times A$ is the pullback of a vector bundle with a holomorphic connection on $A$. If $\dim(A) \geq 2$, then such a connection need not be flat, as in Example \ref{ex:nonlinear} (i).
\end{example}

\subsection{Flat connections and local systems}
Given a connected complex space $M$, let $\Loc(M)$ be the category of local systems of finite dimensional $\C$-vector spaces on $M$. By the GAGA principle, a local system $\mathbb{V}$ on $Y$ defines a flat object $(\mathbb{V}\otimes_{\C}\OO_Y, \Id\otimes d)$ of $\Conn(Y)$. In general, a flat connection on $Y_{\reg}$ may have non-trivial monodromy around the singular points of $Y$. The following result says that this does not happen for the objects of $\Conn(Y)$.

\begin{proposition}\label{prop:locsys}
The functor $\mathbb{V} \longmapsto (\mathbb{V}\otimes_{\C}\OO_Y, \Id\otimes d)$ is an equivalence of categories from $\Loc(Y)$ onto the full subcategory of $\Conn(Y)$ consisting of the flat objects. Consequently, $\mathbf{R}$ induces an equivalence of categories $\Loc(X) \simeq \Loc(Y)$.
\end{proposition}

\begin{proof}
Let $(F, \nabla_F)$ be a flat object of $\Conn(Y)$. We show that each point $y \in Y$ has an open neighborhood $U$ in the analytic topology such that $F\vert_U$ admits a frame that is $\nabla_F$-parallel over $U\cap Y_{\reg}$. Let $(E, \nabla) = \mathbf{S}(F, \nabla_F)$. Then $\nabla$ is flat by Theorem \ref{thm:git} (iv).

Let $x \in \pi^{-1}(y)$ be a point whose orbit is closed in $X^{\sst}$. Then $G_x$ is reductive. By Luna's \'etale slice theorem \cite{Lun73}, there is a finite dimensional $G_x$-module $N$ such that for all sufficiently small open neighborhoods $U$ of $y$ in $Y$, we have a $G$-equivariant biholomorphic map
$$\pi^{-1}(U) \cong G\times^{G_x}\varpi^{-1}(U'),$$
where $\varpi : N \lra N\quot G_x$ is the quotient morphism, and $U'$ is an open neighborhood of $\varpi(0)$. Let $f_1, \ldots, f_m$ be homogeneous generators of the algebra of $G_x$-invariant polynomials on $N$, of positive degrees $d_1, \ldots, d_m$, respectively. We may choose $U$ such that
$$\varpi^{-1}(U') = \{n \in N : |f_i(n)|^{1/d_i} < \epsilon,\ \forall\ i = 1, \ldots, m\},$$
for some $\epsilon > 0$. Since this set is preserved by the maps $n \longmapsto tn$, $0 \leq t \leq 1$, the space $\pi^{-1}(U)$ admits a deformation retraction onto $G\times^{G_x}\{0\} = Gx$. Shrinking $U$ in this way if necessary, we may assume that $F\vert_U$ is trivial. Since $G$ is connected, $\pi^{-1}(U)$ is connected, and hence $U$ is connected.

Since $G_x$ acts trivially on $E_x$ via $\rho_{\can}$, any basis of $E_x$ extends to a well-defined $G$-invariant frame of $E\vert_{Gx}$. This frame is $\nabla$-parallel, because $\nabla$ is strongly adapted to $\rho_{\can}$. Therefore, the local system of $\nabla$-parallel sections of $E$ is trivial on $Gx$, and hence it is trivial on $\pi^{-1}(U)$.

By generic smoothness, there is a dense Zariski open subset $Y' \subseteq Y_{\reg}$ such that $\pi$ is a submersion over $Y'$. Each fiber of $\pi$ contains a unique closed orbit, and this orbit is contained in the closure of every orbit in that fiber. Since $G$ is connected, it follows that the fibers of $\pi$ are connected. Therefore, $\pi^{-1}(U\cap Y') \lra U\cap Y'$ is a surjective submersion with connected fibers, and hence any loop in $U\cap Y'$ is homotopic to the image of a loop in $\pi^{-1}(U\cap Y')$. Since the pullback of $\nabla_F$ to $\pi^{-1}(U\cap Y')$ is the restriction of $\nabla$, which has trivial monodromy over $\pi^{-1}(U)$, the monodromy of $\nabla_F$ over $U\cap Y'$ is trivial. Since $Y$ is normal and $U$ is connected, $U\cap Y'$ is connected. Therefore, $F\vert_{U\cap Y'}$ admits a $\nabla_F$-parallel frame $e'$. By Lemma \ref{lem:parallel} (ii), $e'$ extends to a $\nabla_F$-parallel frame of $F$ over $U\cap Y_{\reg}$. Let $e$ be a frame of $F\vert_U$, and write $e' = e\cdot g$, where $g$ is a holomorphic map from $U\cap Y_{\reg}$ to $\GL_r(\C)$. Since $Y$ is normal and $\codim_Y(Y\setminus Y_{\reg}) \geq 2$, the entries of $g$ and $g^{-1}$ extend to holomorphic functions on $U$. Therefore, $e'$ extends to a frame of $F$ over $U$.

It follows that the sections of $F$ that are $\nabla_F$-parallel over $Y_{\reg}$ form a local system $\mathbb{V}$ on $Y$ such that $\mathbb{V}\otimes_{\C}\OO_Y = F$ and $\Id\otimes d = \nabla_F$. Therefore, the functor in the statement is essentially surjective. Clearly, it is fully faithful. Since the flat objects of $\Conn(X)$ are the local systems on $X$, the last part follows from Theorem \ref{thm:git}.
\end{proof}

\begin{remark}
By \cite{BHP15}, the rational map $X \dashrightarrow X\quot G$ induces an isomorphism of the topological fundamental groups of $X$ and $X\quot G$. This also gives the last part of Proposition \ref{prop:locsys}.
\end{remark}

\section{Rationally connected fibrations and a question of Atiyah}\label{sec:mrc}

\subsection{Bimeromorphic invariance}
Let $f : M \dashrightarrow M'$ be a meromorphic map between compact connected complex manifolds. Then there is a closed analytic subset of $M$ of codimension at least two such that $f$ is holomorphic on its complement $M^\circ$. Given an object $(E_H, \eta)$ of $\Conn_H(M')$, let $f^*(E_H, \eta)$ be the unique extension to $M$ of its pullback to $M^\circ$, which exists by Proposition \ref{prop:codim2}. This defines a functor $f^* : \Conn_H(M') \lra \Conn_H(M)$.

\begin{proposition}\label{prop:bimer}
If $f$ is bimeromorphic, then $f^*$ is an equivalence of categories.
\end{proposition}

\begin{proof}
Let $f' : M' \dashrightarrow M$ be the inverse of $f$, and let $(E_H, \eta)$ be an object of $\Conn_H(M')$. There is a nowhere dense closed analytic subset $A$ of $M'$ such that $f'$ is holomorphic on $M'\setminus A$ and $f'(M'\setminus A) \subseteq M^\circ$. Over $M'\setminus A$, there is a natural parallel isomorphism from $f'^*f^*(E_H, \eta)$ to $(E_H, \eta)$. By Lemma \ref{lem:parallel} (i), it extends to $M'$. Therefore, $f'^*\circ f^*$ is isomorphic to the identity functor of $\Conn_H(M')$. Similarly, $f^*\circ f'^*$ is isomorphic to the identity functor of $\Conn_H(M)$. Hence the result follows.
\end{proof}

\begin{remark}
The functor $f^*$ is an analogue for bundles with holomorphic connections of the rational pullback functor for numerically flat vector bundles in \cite[Theorem 2.9]{Pau26}. For birational invariance of the category of numerically flat vector bundles, see \cite[Proposition 2.8]{Pau26} and the references therein.
\end{remark}

\subsection{Maximal rationally connected fibrations}
Let $X$ be a connected smooth complex projective variety. The {\it maximal rationally connected fibration} of $X$ is a dominant rational map $q : X \dashrightarrow Z$ to a smooth projective variety $Z$, which is a proper morphism with rationally connected fibers over a dense open subset of $Z$, and such that for a very general point $z \in Z$, any rational curve in $X$ that intersects $q^{-1}(z)$ is contained in $q^{-1}(z)$; see \cite{Cam92} and \cite{KMM92}. By a theorem of Graber, Harris and Starr, $Z$ is not uniruled \cite[Corollary 1.4]{GHS03}. We only need the following weaker property of $q$.

\begin{definition}\label{def:rcfib}
Let $q : X \dashrightarrow Z$ be a dominant rational map to a smooth projective variety $Z$. We say that $q$ has {\it rationally connected general fiber} if there is a birational morphism $\beta : X' \lra X$ from a smooth projective variety $X'$ such that $q\circ\beta$ is a morphism whose general fiber is rationally connected.
\end{definition}

Since rational connectedness is a birational invariant of smooth projective varieties, the maximal rationally connected fibration has this property. Note that $q$ in Definition \ref{def:rcfib} need not be a proper morphism over any non-empty open subset of $Z$. For example, consider the projection of a projective space from a point.

The following lemma is well known; see \cite{BdS09} and \cite[Corollary 3.3]{BS26} for vector bundles.

\begin{lemma}\label{lem:rc}
Let $R$ be a rationally connected smooth complex projective variety.
\begin{enumerate}
\item Any object of $\Conn_H(R)$ is isomorphic to the trivial principal $H$-bundle on $R$ with the trivial connection.
\item Any holomorphic map from $R$ to $H$ is constant.
\end{enumerate}
\end{lemma}

\begin{proof}
We may assume that $\dim(R) \geq 1$. Let $(E_H, \eta)$ be an object of $\Conn_H(R)$. Since $R$ is rationally connected, for a general point $x \in R$ there is a morphism $f : \PP^1 \lra R$ such that $x \in f(\PP^1)$ and $f^*TR$ is ample; see \cite[Chapter IV]{Kol96}. By Lemma \ref{lem:P1} (i), $f^*\ad(E_H)$ is trivial. Therefore, $f^*(\Omega_R^2\otimes\ad(E_H))$ is a direct sum of line bundles of negative degrees, and hence it has no non-zero global section. So $\K(\eta)$ vanishes at $x$. Therefore, $\eta$ is flat. Since $R$ is simply connected (see \cite{Cam91} and \cite[Corollary 4.18]{Deb01}), part (i) follows.

Since any two general points of $R$ are contained in the image of a morphism $\PP^1 \lra R$, part (ii) follows from Lemma \ref{lem:P1} (ii).
\end{proof}

\begin{theorem}\label{thm:mrc}
Let $X$ be a connected smooth complex projective variety, and let $q : X \dashrightarrow Z$ be a dominant rational map to a smooth projective variety $Z$ with rationally connected general fiber. Then for any complex Lie group $H$, the functor
$$q^* : \Conn_H(Z) \lra \Conn_H(X)$$
is an equivalence of categories.
\end{theorem}

\begin{proof}
Let $\beta : X' \lra X$ be as in Definition \ref{def:rcfib}, and let $q' = q\circ\beta$. The functors $\beta^*\circ q^*$ and $q'^*$ are isomorphic by Lemma \ref{lem:parallel} (i), and $\beta^*$ is an equivalence of categories by Proposition \ref{prop:bimer}. Therefore, replacing $(X, q)$ by $(X', q')$, we may assume that $q$ is a morphism whose general fiber is rationally connected. Let $Z^0 \subset Z$ be a dense Zariski open subset such that $q$ is smooth over $Z^0$ with rationally connected fibers. Since these fibers are compact and connected, we have $q_*\OO_{q^{-1}(B)} = \OO_B$, for any open subset $B \subseteq Z^0$.

{\it Step 1.} We show that $q^*$ is fully faithful. Clearly, $q^*$ is faithful. Let $(E_H, \eta)$ and $(E'_H, \eta')$ be two objects of $\Conn_H(Z)$, and let $\psi : q^*(E_H, \eta) \lra q^*(E'_H, \eta')$ be a parallel isomorphism. Restricted to a fiber of $q$ over $Z^0$, $\psi$ is a parallel isomorphism between trivial principal $H$-bundles with trivial connections, and hence it is constant. Therefore, over $q^{-1}(Z^0)$, $\psi$ is the pullback of a holomorphic isomorphism $\psi_0 : E_H\vert_{Z^0} \lra E'_H\vert_{Z^0}$. Since $q$ is a submersion over $Z^0$, $\psi_0$ is parallel. By Lemma \ref{lem:parallel} (i), it extends to a parallel isomorphism over $Z$.

{\it Step 2.} Let $(E_H, \eta)$ be an object of $\Conn_H(X)$. We show that its restriction to $q^{-1}(Z^0)$ descends to $Z^0$. Let $B \subset Z^0$ be a small ball such that $q$ admits a holomorphic section $\sigma : B \lra X$ over $B$, and $\sigma^*E_H$ admits a holomorphic section $b$. By Lemma \ref{lem:rc} (i), the restriction of $(E_H, \eta)$ to each fiber of $q$ over $B$ is trivial. Therefore, $b$ extends uniquely to a holomorphic section $\widetilde{b}$ of $E_H$ over $q^{-1}(B)$ that is horizontal along the fibers of $q$. With respect to the trivialization of $E_H\vert_{q^{-1}(B)}$ given by $\widetilde{b}$, the connection $\eta$ is given by an $\h$-valued holomorphic $1$-form $\omega$ on $q^{-1}(B)$ that vanishes along the fibers of $q$. So $\omega$ is a holomorphic section of $(q^*\Omega_B^1)\otimes_{\C}\h$. Since $q_*\OO_{q^{-1}(B)} = \OO_B$, it is the pullback of an $\h$-valued holomorphic $1$-form on $B$. Therefore, the restriction of $(E_H, \eta)$ to $q^{-1}(B)$ is isomorphic to the pullback of the object $\sigma^*(E_H, \eta)$ of $\Conn_H(B)$. As in Step 1, these objects are unique up to unique isomorphisms. So they glue together to give an object $(F_H, \eta_F)$ of $\Conn_H(Z^0)$ whose pullback to $q^{-1}(Z^0)$ is isomorphic to the restriction of $(E_H, \eta)$.

{\it Step 3.} We show that $(F_H, \eta_F)$ extends to $Z$. Let $X^{\rm sm} \subseteq X$ be the open subset consisting of the points at which $q$ is a submersion. Then $Z_1 := q(X^{\rm sm})$ is a Zariski open subset of $Z$ containing $Z^0$. We claim that $\codim_Z(Z\setminus Z_1) \geq 2$. Let $\Delta \subset Z$ be an irreducible divisor contained in $Z\setminus Z^0$. Let $C \subset Z$ be a general complete intersection of $\dim(Z) - 1$ very ample divisors on $Z$. By Bertini's theorem, $C$ is a connected smooth projective curve that intersects both $Z^0$ and $\Delta$, and $X_C := q^{-1}(C)$ is smooth of dimension $\dim(X) - \dim(Z) + 1$. Since $Z$ is normal and the general fiber of $q$ is connected, all the fibers of $q$ are connected, and hence $X_C$ is connected. The general fiber of the morphism $X_C \lra C$ is rationally connected. Then by \cite[Theorem 1.1]{GHS03}, it admits a section $\sigma_C : C \lra X_C$. Let $z \in C\cap\Delta$, and let $x = \sigma_C(z)$. Then $T_zC \subseteq dq(T_xX)$. Since $X_C$ is smooth of the expected dimension at $x$, the composition $T_xX \stackrel{dq}{\lra} T_zZ \lra T_zZ/T_zC$ is surjective. Therefore, $dq(T_xX) = T_zZ$, and hence $z \in Z_1$. So no irreducible divisor of $Z$ is contained in $Z\setminus Z_1$. This proves the claim.

Let $z \in Z_1$. Then there is an open neighborhood $B$ of $z$ in $Z$ and a holomorphic map $\sigma : B \lra X$ such that $q\circ\sigma = \Id_B$. Over $B\cap Z^0$, the object $\sigma^*(E_H, \eta)$ is isomorphic to $(F_H, \eta_F)$. Therefore, $\sigma^*(E_H, \eta)$ is an extension of $(F_H, \eta_F)\vert_{B\cap Z^0}$ to $B$. By Lemma \ref{lem:parallel} (i), such extensions are unique up to unique isomorphisms. So they glue together to give an extension of $(F_H, \eta_F)$ to $Z_1$, which further extends to $Z$ by Proposition \ref{prop:codim2}. We denote this extension also by $(F_H, \eta_F)$. Again by Lemma \ref{lem:parallel} (i), the isomorphism of $q^*(F_H, \eta_F)$ with $(E_H, \eta)$ over $q^{-1}(Z^0)$ extends to $X$. This completes the proof.
\end{proof}

By Remark \ref{rem:vector}, Proposition \ref{prop:bimer} and Theorem \ref{thm:mrc} also hold for the categories $\Conn(M)$ of vector bundles with holomorphic connections.

\begin{remark}\label{rem:compare}
Let $X$, $G$ and $Y = X\quot G$ be as in \S\ref{sec:gitsetup}, and let $\nu : \widetilde{Y} \lra Y$ be a resolution of singularities. By Luna's \'etale slice theorem \cite{Lun73}, the general fiber of $\pi$ is isomorphic to $G\times^{G_x}N_1$, for some $G_x$-module $N_1$. It is unirational, because it is dominated by $G\times N_1$, and $G$ is a rational variety. Therefore, the rational map $X \dashrightarrow \widetilde{Y}$ has rationally connected general fiber, and hence $\Conn(\widetilde{Y}) \simeq \Conn(X)$ by Theorem \ref{thm:mrc}. When $Y$ is singular, Theorem \ref{thm:git} is a finer statement, because it says that these objects come from vector bundles on $Y$ itself. In particular, any holomorphic vector bundle on $\widetilde{Y}$ that admits a holomorphic connection is the pullback of a vector bundle on $Y$. For numerically flat vector bundles, the analogous statement holds for any birational morphism of normal projective varieties whose target is of klt type; see \cite[Proposition 3.6]{Pau26}.
\end{remark}

\subsection{A question of Atiyah}
In \cite{Ati57}, Atiyah asked whether a holomorphic vector bundle on a compact K\"ahler manifold that admits a holomorphic connection also admits a flat holomorphic connection. We refer to \cite{BD24} for a discussion on this question. Theorem \ref{thm:mrc} has the following consequence.

\begin{corollary}\label{cor:atiyah}
Let $q : X \dashrightarrow Z$ be as in Theorem \ref{thm:mrc}, and let $H$ be a linear algebraic group over $\C$. Let $E_H$ be a holomorphic principal $H$-bundle on $X$ that admits a holomorphic connection $\eta$, and let $(F_H, \eta_F)$ be the object of $\Conn_H(Z)$ such that $q^*(F_H, \eta_F) \cong (E_H, \eta)$. Then we have the following.
\begin{enumerate}
\item The isomorphism class of the holomorphic principal $H$-bundle $F_H$ depends only on $E_H$, and not on the choice of $\eta$.
\item $E_H$ admits a flat holomorphic connection if and only if $F_H$ admits a flat holomorphic connection.
\end{enumerate}
\end{corollary}

\begin{proof}
Since $H$ is an affine variety, by Hartogs' theorem any isomorphism of holomorphic principal $H$-bundles over the complement of a closed analytic subset of codimension at least two extends uniquely. Let $\beta : X' \lra X$ be as in Definition \ref{def:rcfib}. Then two holomorphic principal $H$-bundles on $X$ are isomorphic if their pullbacks to $X'$ are isomorphic. So, as in the proof of Theorem \ref{thm:mrc}, we may assume that $q$ is a morphism.

Let $\eta'$ be another holomorphic connection on $E_H$, and let $(F'_H, \eta'_F)$ be the object of $\Conn_H(Z)$ corresponding to $(E_H, \eta')$. Then there is a holomorphic isomorphism $\psi : q^*F_H \lra q^*F'_H$ of principal $H$-bundles on $X$. Let $Z^0$ and $Z_1$ be as in the proof of Theorem \ref{thm:mrc}. The principal $H$-bundles $q^*F_H$ and $q^*F'_H$ are trivial on each fiber of $q$ over $Z^0$, and hence the restriction of $\psi$ to such a fiber is given by a holomorphic map from the fiber to $H$. This map is constant by Lemma \ref{lem:rc} (ii). Therefore, $\psi\vert_{q^{-1}(Z^0)}$ is the pullback of an isomorphism $\psi_0 : F_H\vert_{Z^0} \lra F'_H\vert_{Z^0}$. Given a local holomorphic section $\sigma : B \lra X$ of $q$ over an open subset $B \subseteq Z_1$, the isomorphism $\sigma^*\psi$ is an extension of $\psi_0\vert_{B\cap Z^0}$ to $B$. Therefore, $\psi_0$ extends to $Z_1$, and hence it extends to $Z$ by Hartogs' theorem. This proves (i).

Suppose that $E_H$ admits a flat holomorphic connection $\eta'$, and let $(F'_H, \eta'_F)$ be as above. Since the curvature of $\eta'$ is the pullback of the curvature of $\eta'_F$, and $q$ is dominant, $\eta'_F$ is flat. Since $F'_H \cong F_H$ by (i), $F_H$ admits a flat holomorphic connection. Conversely, if $F_H$ admits a flat holomorphic connection, then so does $q^*F_H \cong E_H$. This proves (ii).
\end{proof}

Taking $q$ to be the maximal rationally connected fibration, it follows from Corollary \ref{cor:atiyah} that the question of Atiyah has an affirmative answer for all smooth complex projective varieties if and only if it has an affirmative answer for those that are not uniruled. In \cite{BI07}, Biswas and Iyer gave an affirmative answer for compact complex manifolds admitting a holomorphic submersion onto a complex torus with rationally connected fibers. The following result is a generalization of this for projective varieties.

\begin{corollary}\label{cor:CY}
Let $X$ be a connected smooth complex projective variety, and let $q : X \dashrightarrow Z$ be its maximal rationally connected fibration. Suppose that $Z$ is bimeromorphic to a compact K\"ahler manifold $Z'$ with $c_1(TZ') = 0$ in $H^2(Z', \R)$. Let $H$ be a connected linear algebraic group over $\C$. Then any holomorphic principal $H$-bundle on $X$ that admits a holomorphic connection also admits a flat holomorphic connection.
\end{corollary}

\begin{proof}
Let $q' : X \dashrightarrow Z'$ be the composition of $q$ with a bimeromorphic map $Z \dashrightarrow Z'$. By Theorem \ref{thm:mrc} and Proposition \ref{prop:bimer}, the functor $q'^* : \Conn_H(Z') \lra \Conn_H(X)$ is an equivalence of categories. Let $E_H$ be a holomorphic principal $H$-bundle on $X$ that admits a holomorphic connection $\eta$, and let $(F'_H, \eta'_F)$ be the corresponding object of $\Conn_H(Z')$. By \cite[Theorem 2.3]{BD24}, $F'_H$ admits a flat holomorphic connection $\eta''_F$. Let $(E''_H, \eta'') := q'^*(F'_H, \eta''_F)$. Then $\eta''$ is flat, and the holomorphic principal $H$-bundles $E''_H$ and $E_H$ are isomorphic outside a closed analytic subset of $X$ of codimension at least two. Since $H$ is affine, we have $E''_H \cong E_H$. Hence the result follows.
\end{proof}

\begin{example}\label{ex:moduli}
Let $C$ be a connected smooth complex projective curve of genus $g \geq 2$. Let $U_C(n, d)$ be the moduli space of semistable vector bundles of rank $n$ and degree $d$ on $C$, and let $\det : U_C(n, d) \lra \mathrm{Pic}^d(C)$ be the determinant morphism. Let $\widetilde{U} \lra U_C(n, d)$ be a resolution of singularities. The fibers of $\det$ are normal unirational projective varieties; see the proof of \cite[Corollary 4.3]{Pau26}. Therefore, the general fiber of the composite morphism $\widetilde{U} \lra \mathrm{Pic}^d(C)$ is a connected smooth projective variety birational to the corresponding fiber of $\det$. So it is unirational, and hence it is rationally connected. Then by Theorem \ref{thm:mrc}, any principal $H$-bundle with a holomorphic connection on $\widetilde{U}$ is the pullback of a principal $H$-bundle with a holomorphic connection on $\mathrm{Pic}^d(C)$. Since $\mathrm{Pic}^d(C)$ is isomorphic to an abelian variety, it does not contain any rational curve, and hence it is the maximal rationally connected quotient of $\widetilde{U}$. Therefore, if $H$ is connected and linear algebraic, then by Corollary \ref{cor:CY}, any holomorphic principal $H$-bundle on $\widetilde{U}$ that admits a holomorphic connection also admits a flat holomorphic connection. For numerically flat vector bundles, an analogous equivalence between $\mathrm{Pic}^d(C)$ and $U_C(n, d)$ itself is proved in \cite[Corollary 4.3]{Pau26}.
\end{example}

\end{document}